\documentclass[11pt,a4paper]{amsart}

\usepackage{amsmath,amsthm,amssymb}
\usepackage{mathtools}
\usepackage{enumitem}
\usepackage{aliascnt}
\usepackage{graphicx}
\usepackage{xcolor}
\usepackage[margin=30mm]{geometry}
\usepackage[hidelinks,pdfusetitle]{hyperref}
\usepackage[nameinlink,noabbrev]{cleveref}

\numberwithin{equation}{section}
\setlist[enumerate,1]{label=\textup{(\roman*)},ref=(\roman*)}
\setlist[itemize]{leftmargin=*}

\newcommand{\R}{\mathbb R}
\newcommand{\C}{\mathbb C}

\newcommand{\cH}{\mathcal H}
\newcommand{\cW}{\mathcal W}
\newcommand{\cT}{\mathcal T}

\newcommand{\cA}{\mathcal A}
\newcommand{\cE}{\mathcal E}
\DeclareMathOperator{\Tr}{Tr}
\DeclareMathOperator{\Div}{Div}

\DeclareMathOperator{\sym}{sym}
\DeclareMathOperator{\Skew}{skew}
\DeclareMathOperator{\tr}{tr}

\DeclarePairedDelimiter{\norm}{\lVert}{\rVert}
\DeclarePairedDelimiter{\abs}{\lvert}{\rvert}
\DeclarePairedDelimiter{\ip}{\langle}{\rangle}

\theoremstyle{plain}
\newtheorem{theorem}{Theorem}[section]
\newaliascnt{lemma}{theorem}
\newtheorem{lemma}[lemma]{Lemma}
\aliascntresetthe{lemma}
\newaliascnt{proposition}{theorem}
\newtheorem{proposition}[proposition]{Proposition}
\aliascntresetthe{proposition}
\newaliascnt{corollary}{theorem}
\newtheorem{corollary}[corollary]{Corollary}
\aliascntresetthe{corollary}

\theoremstyle{definition}
\newaliascnt{definition}{theorem}
\newtheorem{definition}[definition]{Definition}
\aliascntresetthe{definition}
\newaliascnt{assumption}{theorem}
\newtheorem{assumption}[assumption]{Assumption}
\aliascntresetthe{assumption}
\newaliascnt{example}{theorem}

\aliascntresetthe{example}

\theoremstyle{remark}
\newaliascnt{remark}{theorem}

\aliascntresetthe{remark}
\newaliascnt{observation}{theorem}

\aliascntresetthe{observation}

\crefname{theorem}{Theorem}{Theorems}
\crefname{lemma}{Lemma}{Lemmas}
\crefname{proposition}{Proposition}{Propositions}
\crefname{corollary}{Corollary}{Corollaries}
\crefname{definition}{Definition}{Definitions}
\crefname{assumption}{Assumption}{Assumptions}
\crefname{example}{Example}{Examples}
\crefname{remark}{Remark}{Remarks}
\crefname{observation}{Observation}{Observations}

\title[Spatial semigroups in plane Cosserat elasticity]
{Spatial semigroups, surface impedance and sharp decay
in plane Cosserat elasticity on a semi-infinite strip}
\author{Hassam Khan \and Javed Hussain}
\address{Department of Mathematics and Statistics, Institute of Business
Management (IoBM), Karachi, Pakistan}
\email{dr.hassam@iobm.edu.pk}
\address{Department of Mathematics, Sultan Qaboos university, Oman}
\email{j.hussain@squ.edu.om}
\date{26 December 2026}


\begin{document}

\begin{abstract}
We study the spatial evolution of equilibrium fields in a linear isotropic Cosserat elastic strip of width \(L\) occupying a semi-infinite domain. The lateral boundary conditions induce distinct energy spaces and spatial evolution operators. For clamped sides, the square root of twice the minimum elastic energy defines a norm on the trace space, with axial translation generating an exponentially stable analytic contraction semigroup. Under mixed lateral conditions, the solution operators generate a bounded analytic semigroup on \(L^2(0,L)^3\), converging strongly to a projection onto transverse translations determined by the mean entrance displacement and microrotation. Setting
\[
\nu_1=\frac{\pi}{L},
\qquad
\beta=\left(\frac{4\mu_e\mu_c}{(\mu_e+\mu_c)\kappa}\right)^{1/2},
\]
we establish sharp operator-norm asymptotics after subtraction of the limiting projection. The decay is governed by \(e^{-\beta s}\) for \(\beta<\nu_1\), and by \((1+\nu_1s)e^{-\nu_1s}\) for \(\beta\geq\nu_1\), the latter reflecting a nontrivial Jordan block associated with the first transverse mode. The modal impedance operators characterize the finite-energy trace space and determine the leading coefficient of the relative tail energy. Furthermore, as \(\beta\uparrow\nu_1\), with only the curvature coefficient varying, the optimal constants in the state and relative energy estimates diverge at respective orders
$
(\nu_1-\beta)^{-1}
\qquad\text{and}\qquad
(\nu_1-\beta)^{-2}.
$
The analytical expression for the corresponding leading coefficients are determined.
\end{abstract}

\maketitle

\section{Introduction}\label{sec:introduction}
Starting with the pioneering works of Toupin \cite{Toupin} and Knowles \cite{Knowles} on Saint-Venant's principle in linear elasticity, which established inequalities describing the exponential decay of disturbances with increasing distance from the perturbed end of a right cylinder.
This subject has been given much attention in last last century, i.e., for the elastodynamics case please refer to the \cite{Boley2,Boley3}, in the dynamics theory of linear thermoelasticity \cite{Chirita1995, ChiritaQuintanilla1996}. Furthermore, Quintanilla \cite{Quintanilla2001,Quintanilla2001b} extended the analysis to coupled parabolic–hyperbolic systems and established additional exponential decay estimates for semi-infinite cylinders. Motivated by the work of Horgan et al. \cite{HorganPayneWheeler1984}, which was based on parabolic PDEs. \\
Saint-Venant-type principles have also been studied in generalized continuum theories. Ieşan \cite{Iesan1986} and Quintanilla \cite{ChiritaScalia2001} established spatial decay estimates for the dynamical theory of elastic materials with voids. Subsequently, Scalia and Chiriță \cite{ChiritaScalia2001} investigated linear thermoelastic materials with voids, deriving spatial and temporal decay estimates for bounded bodies and Phragmén--Lindelöf-type estimates for unbounded bodies. For a comprehensive treatment of Saint-Venant's principle in linearized Cosserat elasticity, particularly for rods and shells, we refer to Ieşan \cite{Iesan2008} and Bîrsan \cite{Birsan2007}, respectively. More recently, Grbčić Erdelj \cite{GrbcicErdelj2026} examined this principle for a micropolar cantilever beam under pure bending, showing that stress perturbations decay more slowly than in classical elasticity.\\
Prescribing the displacement and microrotation at the end of
a Cosserat strip raises two questions about the equilibrium far
from the loaded end. Which part of the entrance data persists
at large distances, and how rapidly does the elastic energy
stored beyond a cross-section tend to zero? The distinction
matters even for data that are constant across the strip.
Under the mixed lateral conditions, a uniform entrance
microrotation can produce a permanent transverse displacement
although the microrotation itself decays exponentially.

Let $\Omega=(0,\infty)\times(0,L)$ and write
$U=(u_1,u_2,\vartheta_3)^\top$ for the two displacement components
and the independent microrotation. We prescribe $U(0,\cdot)=F$
and consider the static balance equations \eqref{eq:balance}
in the absence of body forces and body couples. On both lateral
sides we impose either $U=0$ or
\[
 u_1=0,\qquad \sigma_{22}=0,\qquad m_{32}=0 .
\]
The latter conditions leave the transverse displacement and
microrotation free to vary, with zero normal stress and
zero couple traction. The energy penalizes the difference
$\partial_1u_2-\partial_2u_1-2\vartheta_3$ as well as the
gradient of $\vartheta_3$. A constant transverse translation
costs no energy and satisfies the mixed conditions. Clamping
excludes this motion.

Classical estimates for Saint-Venant's principle relate the
energy beyond a section to the distance from the loaded end
\cite{HorganKnowles}. 
Berglund \cite{Berglund} treated
self-equilibrated end forces and couples in micropolar elasticity.
Batra \cite{Batra} obtained energy estimates for linear elastic
bodies with microstructure, and Chiri\c{t}\u{a} and Aron
\cite{ChiritaAron1994} used a surface measure of displacement
in nonlinear micropolar cylinders. In finite element calculations
for localized end loads, Nakamura and Lakes \cite{NakamuraLakes}
observed slower energy decay as the characteristic length increased
over part of the range they studied. Their loading differs from
the prescribed entrance traces considered here. For these traces
an energy estimate leaves the limiting displacement undetermined,
since a transverse translation preserves the mixed boundary
conditions and the energy.

An alternative formulation treats the axial coordinate as the
independent variable of an equation on cross-sectional fields.
Mielke \cite{Mielke1988} used a centre manifold to describe
small-strain equilibria on an infinite elastic strip.
Henry and Ramos \cite{HenryRamos} reduced second-order elliptic
boundary problems in cylinders to first-order problems coupled
to an operator Riccati equation by varying the position of a
cross-section. Their subsequent analysis \cite{HenryRamos2008}
treats the initial value problems arising from this factorization.
Orey \cite{Orey} developed this approach for
elliptic boundary problems and overdetermined data.
For positive strongly elliptic pencils, Shkalikov
\cite[Sect.~12.3, Theorem~12.1]{Shkalikov} constructs a
holomorphic semigroup by factorization. In the clamped planar
problem this result gives analyticity on the energy trace space
and an extension to $L^2(0,L)^3$. The identification of the
spaces and the additional operator hypothesis are given in
\cref{subsec:analyticity}. Our variational proof gives
contractivity in the minimum-energy norm and the numerical
range identity \eqref{eq:generator-dissipation} directly from
the slice form.

A closely related construction for a semi-infinite strip is due
to Dell'Oro, Pata and Quintanilla
\cite{DellOroPataQuintanilla2026}. They treat linear elasticity
and thermoelasticity by spatial semigroups. Their Theorem~4.1 identifies the
evolution system. They prove exponential stability in an
equivalent inner product in Sect.~5, establish analyticity in
Theorem~5.2 and deduce backward uniqueness by analytic continuation.
In the isothermal
problem on a strip of width $\pi$, they impose $u_1=0$ and
$\partial_2u_2=0$ on the sides and take the transverse entrance
displacement to have zero mean. Their formulas
\cite[Theorem~3.1, equations~(3.2)--(3.3)]{DellOroPataQuintanilla2026}
already contain terms proportional to $s e^{-ns}$, where $s=x_1$.
In the Cosserat problem the microrotation couples to the displacement
through the force stress, and the skew part of that stress enters
the moment balance. The resulting mean equation has a decaying
solution in addition to the rigid translation. Its decay exponent
can lie on either side of the first transverse frequency.

To see the effect of this coupling, let $g_0$ and $h_0$ be the
averages of the transverse displacement and microrotation at
the entrance. Set
\[
 b=\mu_e+\mu_c,\qquad
 \beta=\left(\frac{4\mu_e\mu_c}{b\kappa}\right)^{1/2},
 \qquad \nu_1=\frac{\pi}{L}.
\]
For a bounded mixed equilibrium, the mean axial shear traction
vanishes. Consequently the cross-sectional averages satisfy
$b\bar u_2'=2\mu_c\bar\vartheta_3$ and
$\bar\vartheta_3(s)=h_0e^{-\beta s}$. Integration gives the
limiting translation
\[
 PF=\left(0,g_0+\frac{2\mu_c}{b\beta}h_0,0\right)^\top .
\]
Even if $g_0=0$, a nonzero $h_0$ leaves a transverse
displacement of $2\mu_ch_0/(b\beta)$.

For arbitrary $L^2$ entrance data we determine the leading
operator after subtracting this translation. Its range is
one-dimensional. Below the threshold $\beta=\nu_1$ the range
lies in the mean subspace. At and above the threshold it is the
eigenline of the first transverse mode at $-\nu_1$. The same
decomposition gives the leading coefficient of the largest
fraction of elastic energy remaining beyond a section.

For comparison, the displacement formulas in \cite{DellOroPataQuintanilla2026} give the geometric exponent $\nu_1$
after rescaling the width and removing the translation. The $n$th displacement block is bounded by
$C(1+\nu_ns)e^{-\nu_ns}$ with $\nu_n=n\pi/L$. For every
$0<\omega<\nu_1$ the product of this bound with $e^{\omega s}$
is bounded uniformly in $s,n$, since
$\nu_n-\omega\ge(1-\omega/\nu_1)\nu_n$. Taking only the first
mode with $f_1=-g_1\ne0$ gives pure decay at $\nu_1$ and excludes
any larger exponent. The Cosserat exponent is strictly smaller precisely when $\beta<\nu_1$.
This comparison concerns the slowest rate over all entrance data.
Data with $h_0=0$ do not excite the decaying mean.

We construct the spatial semigroup $S(s)F=U_F(s,\cdot)$ by
selecting the equilibrium on the half-strip. For clamped sides
the selection is variational. Twice the minimum energy is the
squared norm of the entrance trace, and the same norm at distance
$s$ measures twice the energy of the remaining strip. The
conormal traction at the entrance gives a sector estimate for
the generator in this norm. The argument applies to axially
independent coercive Hermitian slice forms on cylinders with
bounded Lipschitz cross-section
(\cref{thm:clamped-semigroup}). It requires no separation of
the transverse variables.

For mixed sides the impedance has two distinct uses. In
surface-wave theory Fu and Mielke \cite{FuMielke2002} derived
an identity for the surface impedance matrix, which is the solution  or algebraic Riccati  equation, this approach was independent of Stroh formalism  which helped them to proved the uniqueness and existence of surface waves in anisotropic elasticity. Moreover,  Khan, Ghiba,
Madeo and Neff \cite{KhanGhibaMadeoNeff2022} extended this approach to generalized continua, establishing the existence and uniqueness of Rayleigh waves. For the corresponding analysis of Love waves, we refer to \cite{Apetrii2025}. Here the impedance $Z_n$ represents the minimum
energy of the $n$th nonconstant mode and solves the stabilizing
Riccati equation \eqref{eq:modal-riccati}. Its eigenvalues are
comparable to $\nu_n=n\pi/L$, uniformly in $n$. The matrices
$Z_n$ therefore measure the energy of finite-energy traces,
whereas $Z_n/\nu_n$ give an equivalent $L^2$ norm on the
nonconstant modes. In the latter norm the modal sector estimates
are uniform. Including the mean gives a bounded analytic
semigroup on $L^2(0,L)^3$ with compact-resolvent generator
(\cref{thm:mixed-generator}).

The sharp estimate in \cref{thm:sharp-decay} follows from the
competition between the mean and the first nonconstant mode.
Each nonconstant mode has a double spatial root $-\nu_n$ with
a one-dimensional eigenspace and a simple stable root
$-(\nu_n^2+\beta^2)^{1/2}$. The supremum of the uniform
exponential decay rates of $S(s)-P$ is $\min\{\beta,\nu_1\}$.
It is attained exactly when $\beta<\nu_1$. At equality the
mean and the first mode belong to distinct invariant subspaces,
so their common exponent introduces no additional power of $s$.
As $\beta$ increases to $\nu_1$ at fixed width and fixed
force-stress constitutive parameters
, the best constant multiplying $e^{-\beta s}$
diverges like $(\nu_1-\beta)^{-1}$. The corresponding relative
energy constant diverges like $(\nu_1-\beta)^{-2}$.
\Cref{prop:critical-cost} identifies both coefficients.

\Cref{sec:preliminaries,sec:main-results} formulate the problems
and state the principal results. Sections~\ref{sec:estimates}--\ref{sec:regularity}
construct the solution operators and establish their regularity.
\Cref{sec:spatial-asymptotics} proves the sharp estimates.
Appendix~\ref{app:modal-algebra} expresses the coefficient of the first
generalized eigenvector in terms of the entrance data.

\section{Preliminaries and constitutive model}\label{sec:preliminaries}

The lateral constraints determine both the admissible entrance data and
the rigid motions of zero energy. We specify the planar constitutive law
and distinguish the two boundary-value problems at the level of the
first variation.

\subsection{Geometry and notation}\label{subsec:geometry}

Let $\Sigma\subset\R^{d-1}$ be a bounded Lipschitz domain, $d\ge2$.
For $\Omega=(0,\infty)\times\Sigma$ we write
$\Gamma_{\mathrm{in}}=\{0\}\times\Sigma$ and
$\Gamma_{\mathrm{lat}}=(0,\infty)\times\partial\Sigma$.
The coordinate $x_1$ measures distance from the entrance.
We write $\Omega_R=(0,R)\times\Sigma$ and denote the entrance
trace by $\Tr$. The general cylinder will be used for the trace
theory. The constitutive equations below concern the strip
$\Sigma=(0,L)$, $L>0$, with transverse coordinate $x_2$.

The displacement $u=(u_1,u_2)^\top$ and the microrotation
$\vartheta_3$ about the normal to the plane form the field
$U=(u_1,u_2,\vartheta_3)^\top$. Its entrance value is
$F=(f,g,h)^\top$. We use $(\nabla u)_{ij}=\partial_j u_i$,
$(\Div\sigma)_i=\sum_{j=1}^2\partial_j\sigma_{ij}$ and
$A:B=\tr(A^\top B)$ for real matrices. The symbol $\abs{\cdot}$
denotes the Euclidean or Frobenius norm. We write
$\sym A=(A+A^\top)/2$ and $\Skew A=(A-A^\top)/2$.
Physical fields are real. In the complexified spaces inner products
are linear in the first argument, and the energy forms are extended
by Hermitian polarization.

\subsection{Planar energy and constitutive assumptions}
\label{subsec:energy}

The relative rotation is measured by
$r(U)=\partial_1u_2-\partial_2u_1-2\vartheta_3$.
We take the planar stored energy per unit area to be
\begin{equation}\label{eq:energy-density}
 W(u,\vartheta_3)=
 \mu_e\abs{\sym\nabla u}^2
 +\frac{\lambda_e}{2}\abs{\nabla\cdot u}^2
 +\frac{\mu_c}{2}\abs{r(U)}^2
 +\frac{\kappa}{2}\abs{\nabla\vartheta_3}^2 .
\end{equation}
In terms of the characteristic length $L_c>0$ and the curvature
coefficients $\alpha_1,\alpha_2$, we use the parametrization
$\kappa=\mu_e L_c^2\gamma$, $\gamma=\alpha_1+\alpha_2$.
Only $\kappa$ enters the planar curvature energy.

One three-dimensional normalization giving this law uses
$A(\theta)y=\theta\times y$, $K=\nabla\theta$ and the density
\begin{align*}
 W_3={}&\mu_e\abs{\sym\nabla u}^2+
 \tfrac{\lambda_e}{2}\abs{\nabla\cdot u}^2+
 \mu_c\abs{\Skew \nabla u-A(\theta)}^2\\
 &+\mu_e L_c^2\bigl(\alpha_1\abs{\sym K}^2+
 \alpha_2\abs{\Skew K}^2+
 \alpha_3\abs{\tr K}^2\bigr).
\end{align*}
For $u=(u_1,u_2,0)^\top$ and $\theta=(0,0,\vartheta_3)^\top$
independent of $x_3$, the squared relative skew strain is
$\abs{r(U)}^2/2$. Also $\tr K=0$ and
$\abs{\sym K}^2=\abs{\Skew  K}^2
=\abs{\nabla\vartheta_3}^2/2$, which yields
\eqref{eq:energy-density} per unit thickness.

The following conditions ensure positivity in the independent
strain and curvature variables.
\begin{assumption}\label{ass:moduli}
The constitutive parameters $\mu_e$, $\lambda_e$, $ \mu_c$ and $\kappa$ satisfy the following condition
\begin{equation}\label{eq:moduli}
 \mu_e>0,\qquad \lambda_e+\mu_e>0,\qquad
 \mu_c>0,\qquad \kappa>0 .
\end{equation}
\end{assumption}
Strict positivity of the three-dimensional force-strain
energy requires $2\mu_e+3\lambda_e>0$, as is seen by taking
$\nabla u=tI_3$ and $\theta=0$. With $\mu_e>0$ this implies
$\lambda_e+\mu_e>0$, whereas the converse fails.
For a symmetric $2\times2$ matrix $D$,
\[
 \mu_e\abs{D}^2+\frac{\lambda_e}{2}\abs{\tr D}^2
 =\mu_e\abs*{D-\tfrac12(\tr D)I_2}^2
 +\frac{\lambda_e+\mu_e}{2}\abs{\tr D}^2 .
\]
Testing separately on trace-free and spherical matrices gives
necessity of the first two inequalities for strict positivity
of this quadratic form. In particular,
\begin{equation}\label{eq:strain-control}
 W(u,\vartheta_3)\asymp
 \abs{\sym\nabla u}^2+\abs{r(U)}^2+\abs{\nabla\vartheta_3}^2 .
\end{equation}
Here and below $\asymp$ denotes two-sided bounds by positive
constants independent of the fields. The constants may depend on
the constitutive parameters and the cross-section.

For a variation $\Phi=(v_1,v_2,\xi)^\top$, put $v=(v_1,v_2)^\top$.
Differentiating \eqref{eq:energy-density} gives
\begin{equation}\label{eq:first-variation}
\begin{aligned}
 DW(U)[\Phi]
 &=2\mu_e\sym\nabla u:\sym\nabla v
 +\lambda_e(\nabla\cdot u)(\nabla\cdot v)
 +\mu_c r(U)r(\Phi)+\kappa\nabla\vartheta_3\cdot\nabla\xi\\
 &=\sigma:\nabla v + m_3\cdot\nabla\xi-2\mu_c r(U)\xi .
\end{aligned}
\end{equation}
Thus, with $J=\left(\begin{smallmatrix}0&-1\\1&0\end{smallmatrix}\right)$,
the force stress and the active row of the couple stress are
\begin{equation}\label{eq:constitutive-stresses}
 \sigma=2\mu_e\sym\nabla u+\lambda_e(\nabla\cdot u)I_2
       +\mu_c r(U)J,\qquad
 m_3=(m_{31},m_{32})=\kappa(\partial_1\vartheta_3,\partial_2\vartheta_3).
\end{equation}
In particular, $\sigma_{21}-\sigma_{12}=2\mu_c r(U)$.
In the absence of body forces and body couples, stationarity under
compactly supported interior variations gives
\begin{equation}\label{eq:balance}
 \Div\sigma=0,\qquad
 \nabla\cdot m_3+\sigma_{21}-\sigma_{12}=0
 \quad\text{in }\mathcal D'(\Omega).
\end{equation}
Writing $a=2\mu_e+\lambda_e$ and $b=\mu_e+\mu_c$, substitution
of \eqref{eq:constitutive-stresses} into \eqref{eq:balance} yields
\begin{equation}\label{eq:planar-equilibrium}
\begin{aligned}
 a\partial_{11}u_1+b\partial_{22}u_1
 +(a-b)\partial_{12}u_2+2\mu_c\partial_2\vartheta_3&=0,\\
 b\partial_{11}u_2+a\partial_{22}u_2
 +(a-b)\partial_{12}u_1-2\mu_c\partial_1\vartheta_3&=0,\\
 \kappa\Delta\vartheta_3+2\mu_c(\partial_1u_2-\partial_2u_1)
 -4\mu_c\vartheta_3&=0 .
\end{aligned}
\end{equation}

\subsection{Boundary-value problems}\label{subsec:boundary}

For smooth fields, integration of \eqref{eq:first-variation} by
parts on $\Omega_R$ gives the boundary integrand
$(\sigma n)\cdot v+(m_3\cdot n)\xi$, where $n$ is the outward
unit normal. On the two lateral sides $n=\pm e_2$, so the force
traction is $\pm(\sigma_{12},\sigma_{22})^\top$ and the couple
traction is $\pm m_{32}$. In both problems $\Tr U=F$.
The clamped condition prescribes all three lateral traces,
\begin{equation}\label{eq:clamped}
 U=0\quad\text{on }\Gamma_{\mathrm{lat}} .
\end{equation}
In the mixed problem only $u_1$ is prescribed there. Independent
variations of $u_2$ and $\vartheta_3$ give
\begin{equation}\label{eq:mixed}
 u_1=0,\qquad \sigma_{22}=0,\qquad m_{32}=0
 \quad\text{on }\Gamma_{\mathrm{lat}} .
\end{equation}

An ideal guide at each boundary point permits displacement
parallel to $e_2$ and free microrotation. Its only reaction is
along $e_1$. The virtual work of this reaction vanishes for
all variations with first component zero, as required by
\eqref{eq:mixed}.

The weak formulation requires only the essential lateral traces.
Let $U\in H^1(\Omega_R)^3$ for every $R>0$, and define
\[
 E_U(s)=\int_s^\infty\!\int_0^L W(u,\vartheta_3)\,dx_2\,dx_1,
 \qquad s\ge0 .
\]
We call $U$ admissible if $E_U(0)<\infty$ and the essential
lateral conditions of the chosen problem hold in the trace sense.

We write the variational identity for real fields. In its
complexification the test field and its derivatives are conjugated.
\begin{definition}\label{def:weak-equilibrium}
A finite-energy equilibrium with entrance value $F$ is an
admissible field $U$ with $\Tr U=F$ such that
\begin{equation}\label{eq:weak-equilibrium}
 \int_\Omega
 \bigl(\sigma:\nabla v+m_3\cdot\nabla\xi-2\mu_c r(U)\xi\bigr)\,dx=0,
\end{equation}
for every $\Phi\in H^1(\Omega)^3$ vanishing for sufficiently
large $x_1$, with $\Tr\Phi=0$ and with $\Phi=0$ in the clamped
case or $v_1=0$ in the mixed case on $\Gamma_{\mathrm{lat}}$.
\end{definition}

Interior tests give \eqref{eq:balance}. On each $\Omega_R$ the
rows of $\sigma$ and the vector $m_3$ consequently have
square-integrable divergence. Their normal traces are understood
through Green's formula. For such a vector $p$ the functional
$\int_{\Omega_R}(p\cdot\nabla z+(\nabla\cdot p)z)\,dx$ vanishes
on $H_0^1(\Omega_R)$ by density and hence depends only on the
boundary trace of $z\in H^1(\Omega_R)$. Applying this identity
with $R$ beyond the support of a test field in
\eqref{eq:weak-equilibrium} gives the two natural conditions
in \eqref{eq:mixed} in duality with the free lateral traces.

If $U\in H^2((s,t)\times(0,L))^3$ for $0<s<t$, the trace of
$\partial_1u_1$ on each open side is the tangential derivative
of the trace of $u_1$, by smooth approximation and continuity
of the trace maps. It therefore vanishes in the mixed problem.
Since $\sigma_{22}=\lambda_e\partial_1u_1+a\partial_2u_2$ and
$m_{32}=\kappa\partial_2\vartheta_3$, with $a,\kappa>0$,
\eqref{eq:mixed} is then equivalent on these sides to
\begin{equation}\label{eq:mixed-derivatives}
 u_1=0,\qquad \partial_2u_2=0,\qquad \partial_2\vartheta_3=0 .
\end{equation}

\subsection{Energy and trace spaces}\label{subsec:spaces}

For a cylinder with $k$ clamped components put
$H=L^2(\Sigma)^k$, $V=H_0^1(\Sigma)^k$, with the full $H^1$ norm
on $V$. For the mixed strip take instead
$H=\cH=L^2(0,L)^3$ and $V=H_0^1(0,L)\times H^1(0,L)^2$.
In either case set
\begin{equation}\label{eq:cylinder-spaces}
 \cW=H^1(0,\infty;H)\cap L^2(0,\infty;V),\qquad
 \cT=(H,V)_{1/2,2},
\end{equation}
where the interpolation space is defined by the real $K$-method.
We equip $\cW$ with the norm given by
\[\norm{Y}_{\cW}^2=\int_0^\infty
(\norm{Y'}_H^2+\norm{Y}_V^2)\,dx_1.\]
The continuous $H$-valued representative determines $\Tr Y=Y(0)$.

For a bounded Lipschitz domain $D$ we use the Lions--Magenes space
\[
 H_{00}^{1/2}(D)=
 \left\{w\in H^{1/2}(D):
 \int_D\frac{\abs{w(y)}^2}{\operatorname{dist}(y,\partial D)}\,dy
 <\infty\right\},
\]
with squared norm given by the sum of the squared $H^{1/2}$ norm
and the displayed integral. We use the interpolation identities
\[(L^2(D),H_0^1(D))_{1/2,2}=H_{00}^{1/2}(D),\qquad
(L^2(D),H^1(D))_{1/2,2}=H^{1/2}(D),\]
with equivalent norms
\cite[Sect.~2.1]{NOS}. The order of the interpolation
pair is immaterial at exponent $1/2$.

The entrance spaces can be obtained by minimizing the Sobolev
norm of an extension componentwise.
\begin{proposition}\label{prop:entrance-trace}
The trace $\Tr:\cW\to\cT$ is bounded and admits a bounded linear
right inverse. Its range is $H_{00}^{1/2}(\Sigma)^k$ in the
clamped case and
\begin{equation}\label{eq:mixed-trace}
 \cT=H_{00}^{1/2}(0,L)\times H^{1/2}(0,L)^2,
\end{equation}
in the mixed case. For the planar energy these are precisely the
traces of admissible fields, with $k=3$ in the clamped case.
\end{proposition}

\begin{proof}
The compact embedding $V\hookrightarrow H$ follows from the
Rellich--Kondrachov theorem. For $z\in H$ the Riesz
representation theorem defines $Kz\in V$ by $(Kz,v)_V=(z,v)_H$
for all $v\in V$. This map is bounded into $V$, hence compact
as a map into $H$. The identity
$(z,Ky)_H=(Kz,Ky)_V=(Kz,y)_H$ gives self-adjointness and
positivity, and density of $V$ gives injectivity. The compact
spectral theorem yields an orthonormal basis $(e_j)$ of $H$
with $(e_j,v)_V=\lambda_j(e_j,v)_H$ for $v\in V$,
$\lambda_j\ge1$. The vectors $e_j/\sqrt{\lambda_j}$ are
orthonormal in $V$ and complete there by the eigenvector identity.
Writing $z_j=(z,e_j)_H$, minimization in each coordinate gives
\[
 \inf_{v\in V}\bigl(\norm{z-v}_H^2+t^2\norm{v}_V^2\bigr)
 =\sum_j\frac{t^2\lambda_j}{1+t^2\lambda_j}\abs{z_j}^2 .
\]
The minimizer has coefficients $z_j/(1+t^2\lambda_j)$.
They define an element of $V$ since
$\lambda_j/(1+t^2\lambda_j)^2\le 1/(4t^2)$ for $t>0$.
Termwise integration by Tonelli's theorem against $dt/t^2$ on $(0,\infty)$ gives
$(\pi/2)\sum_j\sqrt{\lambda_j}\abs{z_j}^2$, an equivalent
squared interpolation norm since the quadratic and additive
$K$-functionals differ by at most a factor $\sqrt2$.

For $y\in H^1(0,\infty)$, $\abs y^2$ has integrable derivative
and tends to zero at infinity by integrability. Completing the
square gives
\[
 \int_0^\infty(\abs{y'}^2+\lambda\abs y^2)\,dx_1
 =\sqrt\lambda\abs{y(0)}^2+
 \int_0^\infty\abs{y'+\sqrt\lambda y}^2\,dx_1 .
\]
Applying this identity to the coefficients of $Y\in\cW$ and
summing yields
\[
 \inf_{\Tr Y=z}\norm{Y}_{\cW}^2
 =\sum_j\sqrt{\lambda_j}\abs{z_j}^2 .
\]
For finite right-hand side the series
$\sum_j z_j e^{-\sqrt{\lambda_j}x_1}e_j$ converges in $\cW$
by the same identity and has trace $z$ in $H$. This proves
surjectivity and gives a linear lifting. The two range formulas
follow by componentwise interpolation.

Every planar lifting just constructed has finite elastic energy
by \eqref{eq:energy-density}. Conversely, if $U$ is admissible,
choose a smooth axial cutoff equal to one near zero and vanishing
beyond a finite distance. Its product with $U$ belongs to $\cW$
by the local $H^1$ hypothesis and the essential lateral traces,
and has the same entrance value.
\end{proof}

For the mixed strip write $f_n$ for the sine coefficients of $f$
and $g_n,h_n$ for the cosine coefficients of $g,h$, using
$\nu_n=n\pi/L$ and normalization $2/L$ for $n\ge1$.
The constants $g_0,h_0$ are the respective means.
The Dirichlet and Neumann eigenfunctions in the proof have
eigenvalues $1+\nu_n^2$ for the full $H^1$ inner product.
The constant Neumann eigenfunction has eigenvalue one.
Thus, for fixed $L$,
\begin{equation}\label{eq:trace-fourier}
 \norm{F}_{\cT}^2\asymp
 \abs{g_0}^2+\abs{h_0}^2+
 \sum_{n\ge1}\nu_n(\abs{f_n}^2+\abs{g_n}^2+\abs{h_n}^2).
\end{equation}

The distinction between the two energy classes concerns the
transverse mean. Write $\bar w(x_1)=L^{-1}\int_0^L w(x_1,x_2)\,dx_2$.
For clamped fields, the transverse Poincar\'e inequality controls
$\vartheta_3$ by $\partial_2\vartheta_3$. Since
$2\abs{\Skew\nabla u}^2=\abs{r(U)+2\vartheta_3}^2$,
\eqref{eq:strain-control} then controls $\nabla u$ and, by the
same inequality, $u$. Hence $E_U(0)\asymp\norm{U}_{\cW}^2$.

For mixed fields the exact comparison is
\begin{equation}\label{eq:mixed-energy-class}
 E_U(0)\asymp
 \norm{(u_1,u_2-\bar u_2,\vartheta_3)}_{H^1(\Omega)^3}^2
 +L\norm{\bar u_2'}_{L^2(0,\infty)}^2 .
\end{equation}
Indeed $\overline{\partial_2u_1}=0$ by the lateral traces, so
$\bar u_2'=2\overline{(\sym\nabla u)_{12}}$ and
$2\bar\vartheta_3=\bar u_2'-\overline{r(U)}$.
Jensen's inequality bounds both means on the right of these
identities by the corresponding slice norms. The mean-zero
Poincar\'e inequality applied to $\vartheta_3-\bar\vartheta_3$
now controls the full microrotation. The skew identity above
controls $\nabla u$. Applying the transverse Poincar\'e inequalities
to $u_1$ and $u_2-\bar u_2$ gives one direction of
\eqref{eq:mixed-energy-class}. The reverse follows by inserting
$u_2=(u_2-\bar u_2)+\bar u_2$ into \eqref{eq:energy-density}.
These estimates hold first on $\Omega_R$ with constants independent
of $R$, and then on $\Omega$ by monotone convergence.

The mixed energy vanishes precisely on $(0,c,0)^\top$ with
$c$ constant. A finite-energy field need not approach such a
translation. For instance, $(0,\log(1+x_1),0)^\top$ is admissible
and has unbounded mean displacement. 

For an equilibrium, testing \eqref{eq:weak-equilibrium} with
$(0,u_2(x_1),0)^\top$ and $(0,0,\varphi(x_1))^\top$,
$\varphi\in C_c^\infty(0,\infty)$, gives
\[
 (b\bar u_2'-2\mu_c\bar\vartheta_3)'=0,\qquad
 \kappa\bar\vartheta_3''+2\mu_c\bar u_2'-4\mu_c\bar\vartheta_3=0 .
\]
Write $\delta=4\mu_e\mu_c/(b\kappa)$. The classification in
\cref{lem:mean-classification}, which uses only these equations
and the modal energy, gives for finite-energy equilibria
\begin{equation}\label{eq:mean-equilibrium}
 \bar\vartheta_3(x_1)=h_0e^{-\sqrt\delta x_1},\qquad
 \bar u_2(x_1)=g_0+\frac{2\mu_c h_0}{b\sqrt\delta}
 (1-e^{-\sqrt\delta x_1}).
\end{equation}
Consequently $U-(0,g_0+2\mu_c h_0/(b\sqrt\delta),0)^\top$
belongs to $H^1(\Omega)^3$ by \eqref{eq:mixed-energy-class}.
The condition $g_0+2\mu_c h_0/(b\sqrt\delta)=0$ characterizes
global square integrability of an equilibrium. Finite energy
imposes no such restriction on the entrance data.

\section{Main results}\label{sec:main-results}

Clamping suppresses all rigid motions. Under the mixed conditions
\eqref{eq:mixed}, a constant transverse translation has zero energy,
and the entrance microrotation contributes to the translation at
infinity. We first consider the clamped problem on the energy trace
space. For the mixed strip we also consider entrance data in $\cH$
and determine the decay of the component complementary to the rigid
translations. Throughout, $s\ge0$ denotes axial distance. Spectra
are taken on the complexified spaces.

\subsection{The clamped problem}\label{subsec:main-clamped}

Take the clamped spaces $H,V,\cW,\cT$ of
\cref{subsec:spaces}. Let $\mathfrak b$ be a bounded Hermitian
sesquilinear form on $V\times H$, independent of $x_1$, with
\begin{equation}\label{eq:slice-form-bounds}
 c_0\bigl(\norm v_V^2+\norm p_H^2\bigr)
 \le \mathfrak b((v,p),(v,p))
 \le C_0\bigl(\norm v_V^2+\norm p_H^2\bigr)
 \qquad ((v,p)\in V\times H)
\end{equation}
for some $0<c_0\le C_0<\infty$. Set
\[
 B(Y,\Phi)=\int_0^\infty
 \mathfrak b((Y,Y'),(\Phi,\Phi'))\,dx_1,\qquad
 \cW_0=\{\Phi\in\cW:\Tr\Phi=0\}.
\]
For the clamped Cosserat strip, $k=3$ and the diagonal of
$\mathfrak b$ is twice the integral of \eqref{eq:energy-density}
over a cross-section, with $U=v$ and $\partial_1U=p$.
The clamped estimate in \cref{subsec:spaces} holds on each slice
and gives \eqref{eq:slice-form-bounds} under \cref{ass:moduli}.

The minimum extension energy determines the inner product in which
axial translation is contractive.
\begin{theorem}[Clamped spatial semigroup]\label{thm:clamped-semigroup}
Suppose that \eqref{eq:slice-form-bounds} holds. For each $F\in\cT$
there is a unique $U_F\in\cW$ satisfying
\begin{equation}\label{eq:clamped-variational}
 \Tr U_F=F,\qquad B(U_F,\Phi)=0\quad(\Phi\in\cW_0).
\end{equation}
It uniquely minimizes $B(Y,Y)/2$ among $Y\in\cW$ with trace $F$.
The map $\cE F=U_F$ is bounded and linear from $\cT$ to $\cW$.
The impedance $Z:\cT\to\cT^*$, with $\cT^*$ the anti-dual, defined by
\[
 \ip{ZF,G}=q(F,G):=B(\cE F,\cE G),
\]
is an isomorphism, and $\norm F_Z^2:=q(F,F)\asymp\norm F_{\cT}^2$.

The operators $S(s)F=\Tr[U_F(s+\cdot)]$ form an analytic
$C_0$-semigroup on $(\cT,q)$. For some $\omega>0$,
\begin{equation}\label{eq:clamped-tail}
 \frac12\norm{S(s)F}_Z^2
 =\frac12\int_s^\infty
 \mathfrak b((U_F,U_F'),(U_F,U_F'))\,dx_1
 \le \frac12 e^{-2\omega s}\norm F_Z^2 .
\end{equation}
The generator $\cA$ has compact resolvent, and $D(\cA)$ with its
graph norm embeds continuously into $V$. For $F\in D(\cA)$,
\begin{equation}\label{eq:generator-dissipation}
 -2\operatorname{Re}q(\cA F,F)
 =\mathfrak b((F,\cA F),(F,\cA F)),\qquad
 \abs{\operatorname{Im}q(\cA F,F)}
 \le K[-\operatorname{Re}q(\cA F,F)]
\end{equation}
with $K$ independent of $F$. For the clamped planar energy,
$U_F$ is the unique equilibrium of \cref{def:weak-equilibrium}
and the integral in \eqref{eq:clamped-tail}, including its factor
$1/2$, equals $E_{U_F}(s)$.
\end{theorem}

\subsection{The mixed strip}\label{subsec:main-mixed}

For the remainder of this section assume \cref{ass:moduli} and
\eqref{eq:mixed}. We use $\cH=L^2(0,L)^3$ and the mixed trace
space \eqref{eq:mixed-trace}. A bounded solution with entrance
data $F\in\cH$ is a field
\[
 U\in C_b([0,\infty);\cH),\qquad
 U\in H^1((s,t)\times(0,L))^3,\quad(0<s<t<\infty),
\]
with $U(0)=F$ in $\cH$, zero lateral trace of $u_1$ on each such
strip, and satisfying \eqref{eq:weak-equilibrium} for every
$\Phi\in H^1(\Omega)^3$ with $v_1=0$ on $\Gamma_{\mathrm{lat}}$
and axial support compactly contained in $(0,\infty)$.
This formulation allows an infinite energy integral near the entrance.

Write $F_0=(g_0,h_0)^\top$, $F_n=(f_n,g_n,h_n)^\top$ for $n\ge1$,
and denote the corresponding coefficients of $U(s)$ by $X_n(s)$.
In particular $X_0=(\psi_0,\eta_0)^\top$ records only the
transverse displacement and rotation means.
With $\delta=4\mu_e\mu_c/(b\kappa)$ as in \cref{subsec:spaces}, set
\begin{equation}\label{eq:rigid-projection}
 \beta=\sqrt{\delta},\qquad q_0=\frac{2\mu_c}{b\beta},\qquad
 PF=(0,g_0+q_0h_0,0)^\top .
\end{equation}
Here $PF$ is constant across the strip. For $n\ge1$ put
$s_n=(\nu_n^2+\delta)^{1/2}$. The axial derivative matrix is $Q=\operatorname{diag}(a,b,\kappa)$.
The other two matrices of the modal energy are
\begin{equation}\label{eq:modal-energy-matrices}
 R_n=\begin{pmatrix}
 0&-\lambda_e\nu_n&0\\
 (\mu_e-\mu_c)\nu_n&0&-2\mu_c\\
 0&0&0
 \end{pmatrix},\quad
 T_n=\begin{pmatrix}
 b\nu_n^2&0&2\mu_c\nu_n\\
 0&a\nu_n^2&0\\
 2\mu_c\nu_n&0&4\mu_c+\kappa\nu_n^2
 \end{pmatrix}.
\end{equation}
A Riccati solution $Z_n$ is stabilizing if all eigenvalues of $-Q^{-1}(Z_n+R_n)$ have negative real part.

The impedance determines the generator separately on each nonzero
mode. Its normalization by $\nu_n$ gives uniform bounds in the
$L^2$ state space.
\begin{theorem}[Mixed spatial semigroup and spectrum]
\label{thm:mixed-generator}
Each $F\in\cH$ admits a unique bounded solution $U_F$.
The operators $S(s)F=U_F(s)$ form a bounded analytic
$C_0$-semigroup on $\cH$ and satisfy $S(s)P=PS(s)=P$.
Its generator $\cA$ acts by $(\cA F)_n=\cA_n F_n$, where
\begin{equation}\label{eq:mixed-generator-blocks}
 \cA_0=\begin{pmatrix}0&2\mu_c/b\\0&-\beta\end{pmatrix},
 \qquad \cA_n=-Q^{-1}(Z_n+R_n)\quad(n\ge1).
\end{equation}
For each $n\ge1$, $Z_n$ is the unique stabilizing Hermitian
solution of
\begin{equation}\label{eq:modal-riccati}
 (Z_n+R_n^\top)Q^{-1},(Z_n+R_n)=T_n .
\end{equation}
It is real symmetric and satisfies, for constants $c,C>0$
independent of $n$,
\begin{equation}\label{eq:modal-impedance-bounds}
 c\nu_n I_3\le Z_n\le C\nu_n I_3,\qquad
 -\operatorname{Re}(z^*Z_n\cA_n z)
 \ge c\nu_n z^*Z_nz\quad(z\in\C^3).
\end{equation}

The generator has domain
$D(\cA)=H_0^1(0,L)\times H^1(0,L)^2$ with equivalent graph
and product Sobolev norms. Its resolvent is compact and
\begin{equation}\label{eq:mixed-spectrum}
 \sigma(\cA)=\{0,-\beta\}\cup
 \bigcup_{n\ge1}\{-\nu_n,-s_n\}.
\end{equation}
The zero mode has two simple eigenvalues $0$ and $-\beta$.
Each positive mode has a single Jordan block of size two at
$-\nu_n$ and a simple eigenvalue $-s_n$. At an eigenvalue shared
by distinct modes the generalized eigenspace is the direct sum of
the corresponding modal generalized eigenspaces. The spectral
projection at zero is $P$.
\end{theorem}

\subsection{Optimal decay and elastic energy}\label{subsec:main-decay}

The first transverse frequency $\nu_1=\pi/L$ and the material
exponent $\beta$ determine the slowest decaying component.
The polynomial factor in the following estimate records the
Jordan block of the first positive mode. Let $\Pi_1$ project
onto $\ker((\cA_1+\nu_1 I_3)^2)$ along $\ker(\cA_1+s_1 I_3)$
and set $\mathcal N_1=(\cA_1+\nu_1 I_3)\Pi_1$.
Define $K_\infty$ by its Fourier coefficients, with all
unlisted blocks equal to zero,
\[
 \begin{aligned}
 (K_\infty F)_0&=(I_2-P_0)F_0 &&(\beta<\nu_1),\\
 (K_\infty F)_1&=\nu_1^{-1}\mathcal N_1 F_1 &&(\beta\ge\nu_1),
 \end{aligned}
\]
where $P_0(g_0,h_0)^\top=(g_0+q_0h_0,0)^\top$ is the mean
block of $P$.
\begin{theorem}[Sharp spatial decay]\label{thm:sharp-decay}
Define
\begin{equation}\label{eq:decay-profile}
 D(s)=
 \begin{cases}
 e^{-\beta s},&\beta<\nu_1,\\
 (1+\nu_1s)e^{-\nu_1s},&\beta\ge\nu_1 .
 \end{cases}
\end{equation}
There are constants $c,C>0$, depending only on $L$ and the
constitutive parameters, such that
\begin{equation}\label{eq:sharp-operator-decay}
 cD(s)\le\norm{S(s)-P}_{\mathcal L(\cH)}\le CD(s)
 \qquad(s\ge0).
\end{equation}
More precisely, $D(s)^{-1}(S(s)-P)$ converges to the rank-one
operator $K_\infty$ in $\mathcal L(\cH)$ as $s\to\infty$, and
\[
 \lim_{s\to\infty}\frac{\norm{S(s)-P}_{\mathcal L(\cH)}}{D(s)}
 =\begin{cases}
 \sqrt{1+q_0^2},&\beta<\nu_1,\\
 \norm{\mathcal N_1}/\nu_1,&\beta\ge\nu_1 .
 \end{cases}
\]
In particular,
\[
 \sup\left\{\omega\ge0:
 \sup_{s\ge0}e^{\omega s}\norm{S(s)-P}_{\mathcal L(\cH)}
 <\infty\right\}=\min\{\nu_1,\beta\}.
\]
The supremum is attained precisely when $\beta<\nu_1$.
At $\beta=\nu_1$ the decaying mean and the first positive mode have
the same exponential rate, and only the latter contributes a
linear factor in $s$.
\end{theorem}

For the physical energy the relevant trace norm is the quotient
norm modulo $\operatorname{ran}P$. The Fourier normalization of
\cref{subsec:spaces} assigns different weights to constant and
nonconstant modes.
\begin{theorem}[Finite-energy equilibria and tail energy]
\label{thm:tail-energy}
For $F\in\cH$, the bounded solution $U_F$ has finite total
elastic energy if and only if $F\in\cT$. In this case it is the
unique finite-energy equilibrium with trace $F$, and
$U_F-PF\in H^1(\Omega)^3$, where $PF$ is extended constantly
in the axial direction. For every $s\ge0$,
\begin{equation}\label{eq:physical-tail}
 E_{U_F}(s)=
 \frac{L\kappa\beta}{2}\abs{h_0}^2e^{-2\beta s}
 +\frac L4\sum_{n\ge1}X_n(s)^* Z_n X_n(s),
 \qquad X_n(s)=e^{s\cA_n}F_n .
\end{equation}
In particular,
\begin{equation}\label{eq:energy-trace-equivalence}
 E_{U_F}(s)\asymp
 \inf_{G\in\operatorname{ran}P}\norm{S(s)F-G}_{\cT}^2
 \asymp\norm{S(s)F-PF}_{\cT}^2 .
\end{equation}
The optimal uniform relative energy bound satisfies
\begin{equation}\label{eq:sharp-tail-decay}
 \mathcal R(s):=\sup_{\substack{F\in\cT\\E_{U_F}(0)>0}}
 \frac{E_{U_F}(s)}{E_{U_F}(0)}
 \asymp D(s)^2\qquad(s\ge0),
\end{equation}
with comparison constants in \eqref{eq:energy-trace-equivalence}
and \eqref{eq:sharp-tail-decay} independent of $s$ and the data.
For the matrix norm induced by $\norm z_{Z_1}^2=z^*Z_1z$,
\[
 \lim_{s\to\infty}\frac{\mathcal R(s)}{D(s)^2}
 =\begin{cases}
 1,&\beta<\nu_1,\\
 \norm{\mathcal N_1}_{Z_1}^2/\nu_1^2,&\beta\ge\nu_1 .
 \end{cases}
\]
\end{theorem}

\section{Auxiliary estimates and trace theory}\label{sec:estimates}

We work under \cref{ass:moduli}. The clamped slice estimate holds
for arbitrary axial derivatives. In the mixed problem the same
estimate holds on the nonconstant transverse modes, with constants
independent of the frequency. Throughout this section $c,C>0$ may
depend on $L$ and the constitutive paramters.

\subsection{Slice coercivity and trace estimates}
\label{subsec:coercivity}

For a planar slice $v=(v_1,v_2,v_3)^\top$ with axial derivative
$p=(p_1,p_2,p_3)^\top$, write
\[
 G=\begin{pmatrix}p_1&\partial_2v_1\\p_2&\partial_2v_2\end{pmatrix},
 \qquad r=p_2-\partial_2v_1-2v_3 .
\]
Denote the integral of \eqref{eq:energy-density} over this slice by
$w(v,p)$. All unqualified $L^2$ norms in the next estimate are
over $(0,L)$.

\begin{lemma}\label{lem:slice-coercivity}
Let $v\in H^1(0,L)^3$, $p\in L^2(0,L)^3$. Suppose either that
$v\in H_0^1(0,L)^3$ or that $v_1\in H_0^1(0,L)$ and
$\bar v_2=\bar v_3=0$. Then
\begin{equation}\label{eq:slice-comparison}
 w(v,p)\asymp \norm p_{L^2}^2+\norm v_{H^1(0,L)^3}^2 .
\end{equation}
\end{lemma}

\begin{proof}
By \eqref{eq:strain-control}, $w(v,p)$ is comparable to
\[
 \norm{\sym G}_{L^2}^2+\norm r_{L^2}^2+
 \norm{p_3}_{L^2}^2+\norm{\partial_2v_3}_{L^2}^2 .
\]
In either case the transverse Poincar\'e inequality gives
$\norm{v_3}_{L^2}\le \nu_1^{-1}\norm{\partial_2v_3}_{L^2}$.
Since $2\abs{\Skew G}^2=\abs{r+2v_3}^2$, the displayed sum
controls $\norm G_{L^2}^2$. Applying the same Poincar\'e inequality
to $v_1,v_2$ proves the lower bound. The upper bound follows
from the triangle inequality.
\end{proof}

For the abstract clamped form of \cref{subsec:main-clamped},
\eqref{eq:slice-form-bounds} and the bounded lifting in
\cref{prop:entrance-trace} give
\begin{equation}\label{eq:clamped-trace-infimum}
 \inf_{\substack{Y\in\cW\\\Tr Y=F}} B(Y,Y)
 \asymp \norm F_{\cT}^2 .
\end{equation}
Indeed, trace continuity gives the lower bound for every extension,
and evaluation on the lifting gives the upper bound. The estimate
does not require existence of a minimizer.

For the mixed strip use the Fourier normalization of
\cref{subsec:spaces}. For $n\ge1$ the field associated with
$X_n=(\phi_n,\psi_n,\eta_n)^\top$ is
\[
 (\phi_n\sin(\nu_n x_2),\ \psi_n\cos(\nu_n x_2),\
                    \eta_n\cos(\nu_n x_2))^\top .
\]
The mean is $(0,\psi_0,\eta_0)^\top$ with
$\psi_0=\bar u_2$, $\eta_0=\bar\vartheta_3$.
For $z,p\in\C^3$ define
\begin{equation}\label{eq:modal-density}
 d_n(z,p)=p^*Qp+2\operatorname{Re}(p^*R_nz)+z^*T_nz .
\end{equation}
In fact, setting $\nu=\nu_n$, substitution in
\eqref{eq:energy-density} gives
\begin{align}
 d_n(z,p)
 &=2\mu_e(\abs{p_1}^2+\nu^2\abs{z_2}^2)
   +\lambda_e\abs{p_1-\nu z_2}^2
   +\mu_e\abs{p_2+\nu z_1}^2 \notag\\
 &\quad+\mu_c\abs{p_2-\nu z_1-2z_3}^2
   +\kappa(\abs{p_3}^2+\nu^2\abs{z_3}^2).
 \label{eq:modal-strains}
\end{align}
Expansion yields exactly the matrices in
\eqref{eq:modal-energy-matrices}. For the constant mode put
\begin{equation}\label{eq:mean-density}
 d_0=\mu_e\abs{\psi_0'}^2+
 \mu_c\abs{\psi_0'-2\eta_0}^2+\kappa\abs{\eta_0'}^2 .
\end{equation}
For almost every axial coordinate,
\begin{equation}\label{eq:slice-parseval}
 \int_0^L W(u,\vartheta_3)\,dx_2
 =\frac L2 d_0+\frac L4\sum_{n\ge1}d_n(X_n,X_n').
\end{equation}
To justify this identity on any bounded axial interval on which
$U$ is $H^1$, expand the first component in sines and the other
two in cosines. The transverse derivatives have the differentiated
coefficients by integration by parts, using the zero endpoint
traces of $u_1$ and the vanishing of the sine test functions.
Axial weak differentiation commutes with each coefficient
functional. Parseval's identity applied to each strain gives
\eqref{eq:slice-parseval}, since the squared norms of the constant
and nonconstant basis functions are $L$ and $L/2$, respectively.

The following estimates separate the cost of prescribing a
nonconstant mode from that of prescribing the mean.
\begin{lemma}\label{lem:modal-trace-cost}
Uniformly for $n\ge1$,
\begin{align}
 d_n(z,p)&\asymp \abs p^2+\nu_n^2\abs z^2,
 \label{eq:modal-coercivity}\\
 \inf_{X(0)=z}\int_0^\infty d_n(X,X')\,ds
 &\asymp \nu_n\abs z^2 ,
 \label{eq:modal-trace-cost}
\end{align}
where the infimum is over $H^1(0,\infty;\C^3)$. For the mean,
the infimum of $\int_0^\infty d_0\,ds$ over pairs in $H^1(0,R)^2$ for every $R>0$
 with entrance values $(g_0,h_0)$ and finite integral
is $\kappa\beta\abs{h_0}^2$.
\end{lemma}

\begin{proof}
Apply \cref{lem:slice-coercivity} to a single nonconstant mode
with coefficients $z,p$. Its slice energy is $Ld_n(z,p)/4$,
and $1+\nu_n^2\asymp\nu_n^2$ since $\nu_n\ge\pi/L$.
For $X\in H^1(0,\infty;\C^3)$, integration of
$(\abs X^2)'=2\operatorname{Re}(X^*X')$ gives
\[
 \int_0^\infty(\abs{X'}^2+\nu_n^2\abs X^2)\,ds
 =\nu_n\abs{X(0)}^2+\int_0^\infty\abs{X'+\nu_n X}^2\,ds .
\]
The boundary term at infinity vanishes as in the proof of
\cref{prop:entrance-trace}. Taking $X(s)=e^{-\nu_ns}z$
gives the matching upper bound.

For the mean, completion of the square gives
\begin{equation}\label{eq:mean-square}
 d_0=b\abs*{\psi_0'-\frac{2\mu_c}{b}\eta_0}^2
       +\kappa(\abs{\eta_0'}^2+\beta^2\abs{\eta_0}^2).
\end{equation}
Finite integral implies $\eta_0\in H^1(0,\infty)$.
The scalar version of the preceding identity bounds the integral
from below by $\kappa\beta\abs{h_0}^2$. Equality holds for
$\eta_0(s)=h_0e^{-\beta s}$ and
$\psi_0(s)=g_0+(2\mu_c/b)\int_0^s\eta_0(t)\,dt$.
\end{proof}

In particular, for mixed data $F\in\cT$,
\begin{equation}\label{eq:mixed-trace-cost}
 \inf_{\substack{U\ {\rm admissible}\\\Tr U=F}} E_U(0)
 \asymp L\left(\abs{h_0}^2+\sum_{n\ge1}\nu_n\abs{F_n}^2\right)
 \asymp \inf_{G\in\operatorname{ran}P}\norm{F-G}_{\cT}^2 .
\end{equation}
The lower bound follows by integrating \eqref{eq:slice-parseval}.
For the upper bound the exponential extensions in the proof
converge after summation in $\cW$ on the nonconstant modes by
\eqref{eq:trace-fourier}. Adding the minimizing mean gives an
admissible field. The last comparison follows from
\eqref{eq:trace-fourier} by minimizing over constant transverse
translations.

\par\noindent\emph{Three-dimensional clamping.}
For $W_3$ in \cref{subsec:energy}, assume $\mu_e,\mu_c,L_c>0$,
$2\mu_e+3\lambda_e>0$ and a curvature form bounded below by
$c\abs K^2$ with $c>0$. Impose $u=\theta=0$ on the lateral
boundary. On each slice, transverse Poincar\'e controls
$\norm{\theta}_{L^2}$ by $\norm{K}_{L^2}$. Since
$\abs{A(\theta)}^2=2\abs{\theta}^2$, the relative skew strain
then controls $\operatorname{skew}\nabla u$ in $L^2$ together
with $K$. The symmetric strain is controlled by the first two
terms of $W_3$, and transverse Poincar\'e controls $u$.
The reverse bound follows from boundedness of the coefficients.
Thus \eqref{eq:slice-form-bounds} holds with $k=6$, and
\cref{thm:clamped-semigroup} applies.

\subsection{Modal system and uniform estimates}
\label{subsec:modes}

Fix $n\ge1$ and write $\nu=\nu_n$, $X=X_n$. Testing
\eqref{eq:weak-equilibrium} against the $n$th mode with amplitude
$Y\in C_c^\infty(0,\infty;\C^3)$ gives, by polarization of
\eqref{eq:modal-density},
\[
 \int_0^\infty
 \bigl[Y'^*(QX'+R_nX)+Y^*(R_n^\top X'+T_nX)\bigr]\,ds=0 .
\]
Thus $QX''+(R_n-R_n^\top)X'-T_nX=0$ in distributions, or
\begin{equation}\label{eq:modal-ode}
\begin{aligned}
 a\phi_n''-b\nu^2\phi_n-(a-b)\nu\psi_n'-2\mu_c\nu\eta_n&=0,\\
 b\psi_n''-a\nu^2\psi_n+(a-b)\nu\phi_n'-2\mu_c\eta_n'&=0,\\
 \kappa\eta_n''-(\kappa\nu^2+4\mu_c)\eta_n
             +2\mu_c\psi_n'-2\mu_c\nu\phi_n&=0 .
\end{aligned}
\end{equation}
Since $Q$ is invertible, the equation gives $X''\in L^2_{\rm loc}$
and iteration gives smoothness. The constant coefficient system
extends each solution uniquely to $s=0$.

We next identify the initial pairs $(X(0),X'(0))$ that give
bounded solutions. This construction precedes the identification
of the impedance in \cref{subsec:riccati}.
\begin{lemma}\label{lem:stable-graph}
For each $z\in\C^3$ there is exactly one bounded solution of
\eqref{eq:modal-ode} with $X(0)=z$. It is also the unique
finite-energy solution with that trace. The corresponding initial
pairs form the graph of a real matrix $A_n$, and
$X(s)=e^{sA_n}z$. The Jordan form of $A_n$ consists of a block
of size two at $-\nu_n$ and a simple block at $-s_n$.
\end{lemma}

\begin{proof}
The characteristic matrix is
\[
 C_n(\rho)=
 \begin{pmatrix}
 a\rho^2-b\nu^2&-(a-b)\nu\rho&-2\mu_c\nu\\
 (a-b)\nu\rho&b\rho^2-a\nu^2&-2\mu_c\rho\\
 -2\mu_c\nu&2\mu_c\rho&\kappa(\rho^2-\nu^2)-4\mu_c
 \end{pmatrix}.
\]
Set $t=\rho^2-\nu^2$ and let $M$ be the upper left $2\times2$
block. Then $\det M=ab t^2$ and
$\operatorname{adj}(M)(\nu,\rho)^\top=at(\nu,\rho)^\top$.
Expansion along the last row and column gives
\begin{equation}\label{eq:modal-determinant}
 \det C_n(\rho)=ab t^2(\kappa t-4\mu_c)+4\mu_c^2at^2
 =ab\kappa(\rho^2-\nu^2)^2(\rho^2-s_n^2).
\end{equation}
At $\rho=\pm\nu$ the principal minor on indices $1,3$ equals
$-4\mu_c(\lambda_e+\mu_e)\nu^2\ne0$. Hence both double
roots have one-dimensional kernels.

The first-order matrix for $(X,X')$ is
\[
 M_n=\begin{pmatrix}0&I_3\\
 Q^{-1}T_n&-Q^{-1}(R_n-R_n^\top)\end{pmatrix}.
\]
Block elimination gives
$\det(\rho I_6-M_n)=\det C_n(\rho)/\det Q$ for $\rho\ne0$
and hence identically. Its eigenvectors are $(v,\rho v)$ with
$v\in\ker C_n(\rho)$. The negative roots therefore span, with
their generalized eigenvectors, a three-dimensional invariant
subspace. On this subspace both $X$ and $X'$ decay exponentially
up to a linear factor. Any nonzero component from a positive root
produces in $X$ a growing exponential times a polynomial whose
leading coefficient is a nonzero eigenvector component $v$.
Taking the largest such root excludes cancellation. Either boundedness
of $X$ or finiteness of $\int_0^\infty d_n(X,X')\,ds$
selects precisely the stable subspace by \eqref{eq:modal-coercivity}.

On any solution,
\begin{equation}\label{eq:modal-flux}
 \frac{d}{ds}\operatorname{Re}\bigl[X^*(QX'+R_nX)\bigr]
 =d_n(X,X').
\end{equation}
For a decaying solution with $X(0)=0$, integration gives zero
total modal energy. By \eqref{eq:modal-coercivity}, $X=0$.
Projection onto the first three coordinates is therefore injective
on the stable subspace and, by dimension, bijective. Write its
inverse as $z\mapsto(z,A_nz)$. Conjugation invariance gives a
real matrix. Invariance under $e^{sM_n}$ gives $X'=A_nX$ and
identifies $A_n$ with the restriction of $M_n$ in these coordinates.
\end{proof}

The gap $s_n-\nu_n=\delta/(s_n+\nu_n)$ tends to zero. The next
bounds avoid division by this gap.
\begin{proposition}\label{prop:uniform-modal}
For every $n\ge1$ and $z\in\C^3$,
\begin{equation}\label{eq:graph-modal-bounds}
 c\nu_n\abs z\le\abs{A_nz}\le C\nu_n\abs z .
\end{equation}
For each integer $j\ge0$ there is $C_j$ independent of $n,s$
such that
\begin{equation}\label{eq:modal-polynomial-bound}
 \norm{A_n^j e^{sA_n}}\le
 C_j\nu_n^j(1+\nu_ns)^2e^{-\nu_ns}\qquad(s\ge0).
\end{equation}
Moreover,
\begin{equation}\label{eq:sharp-positive-modes}
 \norm{e^{sA_1}}\asymp (1+\nu_1s)e^{-\nu_1s},
 \qquad
 \sup_{n\ge2}\norm{e^{sA_n}}\le C e^{-3\nu_1s/2}.
\end{equation}
All matrix norms are induced by the Euclidean norm.
\end{proposition}

\begin{proof}
Let $X=e^{sA_n}z$. Integration by parts in the modal weak equation
gives orthogonality to every $H^1$ variation of zero trace, since
the momentum $QX'+R_nX$ decays and the variation tends to zero.
Expanding the quadratic form at $X$ shows that adding such a
variation increases the integral by its own modal energy. Thus
\eqref{eq:modal-trace-cost} and \eqref{eq:modal-coercivity} give
\[
 \norm{X'}_{L^2}^2+\nu_n^2\norm X_{L^2}^2\le C\nu_n\abs z^2 .
\]
Here the norms are on the half-line. Since $\norm{R_n}\le C\nu_n$
and $\norm{T_n}\le C\nu_n^2$, the equation yields
$\norm{X''}_{L^2}\le C\nu_n^{3/2}\abs z$.
Consequently
$\abs{A_nz}^2=\abs{X'(0)}^2\le
2\norm{X'}_{L^2}\norm{X''}_{L^2}\le C\nu_n^2\abs z^2$.
The product of the three singular values of $A_n$ is
$\abs{\det A_n}=\nu_n^2s_n\ge\nu_n^3$. Bounding the largest
two by $C\nu_n$ gives the lower bound in \eqref{eq:graph-modal-bounds}.

By unitary Schur triangularization, $A_n$ is unitarily similar
to $D_n+N_n$ with $D_n$ diagonal and $N_n$ strictly upper
triangular. Then $\norm{e^{sD_n}}\le e^{-\nu_ns}$ and
$\norm{N_n}\le C\nu_n$ by \eqref{eq:graph-modal-bounds}.
Iterate the identity
\[
 e^{s(D_n+N_n)}=e^{sD_n}+
 \int_0^s e^{(s-t)D_n}N_ne^{t(D_n+N_n)}\,dt .
\]
Every product containing three strictly upper triangular factors
separated by diagonal matrices vanishes in dimension three.
The terms with $k=0,1,2$ factors are bounded by
$e^{-\nu_ns}(C\nu_ns)^k/k!$. Multiplication by $A_n^j$ gives
\eqref{eq:modal-polynomial-bound}. For $n\ge2$ absorb the
polynomial using $\sup_{r\ge0}(1+r)^2e^{-r/4}<\infty$ and
$3\nu_n/4\ge3\nu_1/2$.

For the fixed first mode choose a Jordan chain $v,w$ satisfying
$(A_1+\nu_1I_3)w=v\ne0$ and $(A_1+\nu_1I_3)v=0$.
The corresponding solutions are $e^{-\nu_1s}v$ and
$e^{-\nu_1s}(w+sv)$. Together with the eigenvector at $-s_1$
they give the upper bound in \eqref{eq:sharp-positive-modes}.
Linear independence gives $\abs{w+sv}\ge c(1+\nu_1s)$ by
equivalence of norms in this fixed basis. Evaluation on $w$
proves the lower bound.
\end{proof}

\subsection{The zero mode}\label{subsec:zero-mode}

The entrance problem for bounded solutions allows infinite energy
near $s=0$. We therefore classify the mean solutions before
imposing either boundedness or finite energy.

\begin{lemma}\label{lem:mean-classification}
Every distributional solution of the mean equations on $(0,\infty)$
has the form
\begin{equation}\label{eq:general-mean}
\begin{aligned}
 \eta_0(s)&=\frac{J_0}{2\mu_e}+c_+e^{\beta s}+c_-e^{-\beta s},\\
 \psi_0(s)&=c_*+\frac{J_0}{\mu_e}s+
 q_0(c_+e^{\beta s}-c_-e^{-\beta s}),
\end{aligned}
\end{equation}
for constants $J_0,c_*,c_+,c_-$. Boundedness at infinity and
finite mean energy are each equivalent to $J_0=c_+=0$.
For entrance means $g_0,h_0$, the selected solution has limit
$(g_0+q_0h_0,0)^\top$ and contributes
$L\kappa\beta\abs{h_0}^2e^{-2\beta s}/2$ to $E_U(s)$.
\end{lemma}

\begin{proof}
The mean tests used in \cref{subsec:spaces} are supported away
from the entrance and yield
\[
 b\psi_0'-2\mu_c\eta_0=J_0,\qquad
 \kappa\eta_0''+2\mu_c\psi_0'-4\mu_c\eta_0=0 ,
\]
since a distribution with zero derivative on an interval is
constant. Elimination gives
$(\eta_0-J_0/(2\mu_e))''=\beta^2(\eta_0-J_0/(2\mu_e))$.
Factoring the scalar operator into $\partial_s-\beta$ and
$\partial_s+\beta$ and using the integrating factors
$e^{-\beta s}$ and $e^{\beta s}$ gives the first line of
\eqref{eq:general-mean}. Integration of the flux equation gives
the second. Boundedness first excludes $c_+$ and then $J_0$.
For finite energy, the first square in \eqref{eq:mean-square}
equals $\abs{J_0}^2/b$, forcing $J_0=0$, and integrability of
$\abs{\eta_0}^2$ forces $c_+=0$. Conversely the remaining terms
are bounded and have integrable density. The entrance conditions
give $c_-=h_0$ and $c_*=g_0+q_0h_0$. Substitution into
\eqref{eq:mean-square} yields
$d_0(t)=2\kappa\beta^2\abs{h_0}^2e^{-2\beta t}$.
Integration over $(s,\infty)$ with the factor $L/2$ from
\eqref{eq:slice-parseval} gives the stated energy.
\end{proof}

The selected mean satisfies
\[
 X_0(s)=\bigl[P_0+e^{-\beta s}(I_2-P_0)\bigr]F_0 .
\]
Thus the projection acting as $P_0$ on the mean and as zero
on the positive modes is precisely $P$ in \eqref{eq:rigid-projection}.
It is bounded on $\cH$ and $\cT$ by Parseval's identity and
\eqref{eq:trace-fourier}, respectively. Its kernel consists of
the data satisfying $g_0+q_0h_0=0$.

\section{Existence and uniqueness}\label{sec:well-posedness}

For clamped lateral boundaries the minimum of the energy at fixed
entrance trace defines a positive quadratic form on $\cT$. In the
mixed strip the same construction applies to each nonconstant mode.
The mean evolves separately according to \cref{lem:mean-classification}.

\subsection{Minimum-energy extension and impedance}
\label{subsec:impedance}

Let $H,V,\cW,\cT$ be the clamped spaces of \cref{subsec:spaces},
and let $\mathfrak b$ satisfy \eqref{eq:slice-form-bounds}.
We use the form $B$ and the zero-trace subspace $\cW_0$ of
\cref{subsec:main-clamped}. The entrance functional of an
equilibrium depends only on the trace of the test field.

\begin{proposition}\label{prop:minimum-extension}
For each $F\in\cT$, problem \eqref{eq:clamped-variational}
has a unique solution $\cE F$. The map $\cE:\cT\to\cW$ is
linear and bounded. There is a unique bounded operator
$Z:\cT\to\cT^*$ satisfying
\begin{equation}\label{eq:entrance-functional}
 B(\cE F,\Phi)=\ip{ZF,\Tr\Phi}\qquad(\Phi\in\cW).
\end{equation}
It is an isomorphism onto the anti-dual, and
\begin{equation}\label{eq:minimum-identity}
 \ip{ZF,F}=\min_{\Tr Y=F}B(Y,Y)\asymp\norm F_{\cT}^2 .
\end{equation}
\end{proposition}

\begin{proof}
Integration of \eqref{eq:slice-form-bounds} shows that $B$ is
an inner product inducing an equivalent Hilbert norm on $\cW$.
By \cref{prop:entrance-trace}, $\cW_0$ is closed and $\Tr$ has a
bounded linear right inverse $J_{\rm in}$. Let $\Pi_0$ be the
$B$-orthogonal projection onto $\cW_0$. Then
$\cE F=(I-\Pi_0)J_{\rm in}F$ has trace $F$ and is orthogonal
to $\cW_0$. These properties determine $\cE F$ uniquely, since
the difference of two such extensions belongs to $\cW_0$ and
its orthogonal complement. For $\Tr Y=F$,
\[
 B(Y,Y)=B(\cE F,\cE F)+B(Y-\cE F,Y-\cE F).
\]
This proves strict minimality. The comparison in
\eqref{eq:minimum-identity} follows from
\eqref{eq:clamped-trace-infimum}.

For $\Phi\in\cW$ one has $\Phi-\cE\Tr\Phi\in\cW_0$, whence
$B(\cE F,\Phi)=B(\cE F,\cE\Tr\Phi)$. Thus
$q(F,G)=B(\cE F,\cE G)$ defines the operator in
\eqref{eq:entrance-functional}, uniquely by surjectivity of $\Tr$.
The norm comparison makes $(\cT,q)$ a Hilbert space with the
same continuous anti-dual as $\cT$. The Riesz representation
theorem on this space gives the asserted isomorphism.
\end{proof}

For the clamped strip, \cref{lem:slice-coercivity} and
\eqref{eq:strain-control} identify the admissible class with
$\cW$. Polarization of twice the stored energy gives
$B(U,\Phi)=\int_\Omega DW(U)[\Phi]\,dx$ for real fields.
To pass from \eqref{eq:weak-equilibrium} to all tests in
$\cW_0$, choose a smooth cutoff $\chi$ on $[0,\infty)$ equal to
one on $[0,1]$ and zero on $[2,\infty)$. For $\Phi\in\cW_0$,
$\chi(x_1/R)\Phi\to\Phi$ in $\cW$ as $R\to\infty$. Indeed the
tails of $\Phi$ and $\Phi'$ tend to zero in $L^2(V)$ and $L^2(H)$,
respectively, and the derivative of the cutoff contributes at most
$R^{-1}\norm{\chi'}_\infty\norm{\Phi}_{L^2(0,\infty;H)}$.
By continuity of $B$ the two weak formulations are equivalent.
Hence $\cE F$ is the unique clamped finite-energy equilibrium.

\subsection{Modal impedance and the Riccati equation}
\label{subsec:riccati}

Assume \cref{ass:moduli} and the mixed conditions \eqref{eq:mixed}.
Fix $n\ge1$. In \eqref{eq:modal-strains} the terms quadratic in
$p$ give $Q=\operatorname{diag}(a,b,\kappa)$. The cross term is
\[
 2\operatorname{Re}\bigl(
 -\lambda_e\nu_n\overline{p_1}z_2
 +(\mu_e-\mu_c)\nu_n\overline{p_2}z_1
 -2\mu_c\overline{p_2}z_3\bigr).
\]
The remaining terms are
\[
 b\nu_n^2\abs{z_1}^2+a\nu_n^2\abs{z_2}^2
 +(4\mu_c+\kappa\nu_n^2)\abs{z_3}^2
 +4\mu_c\nu_n\operatorname{Re}(\overline{z_1}z_3).
\]
These expressions fix the order of $R_n$ and $R_n^\top$ in
\eqref{eq:modal-energy-matrices} and in the axial momentum
$QX'+R_nX$.

For $X,Y\in H^1(0,\infty;\C^3)$ define the polarized modal form
\begin{equation}\label{eq:polarized-modal}
 B_n(X,Y)=\int_0^\infty
 \bigl[Y'^*(QX'+R_nX)+Y^*(R_n^\top X'+T_nX)\bigr]\,ds .
\end{equation}
It has diagonal $\int_0^\infty d_n(X,X')\,ds$. The normalization
in \eqref{eq:slice-parseval} assigns the factor $L/4$ to this
diagonal in the physical energy.

\begin{proposition}\label{prop:stabilizing-impedance}
Let $A_n$ be the stable graph matrix of \cref{lem:stable-graph}
and put $X_z(s)=e^{sA_n}z$. The matrix defined by
$w^*Z_nz=B_n(X_z,X_w)$ satisfies
\begin{equation}\label{eq:traction-matrix}
 Z_n=-QA_n-R_n .
\end{equation}
It is the unique stabilizing Hermitian solution of
\eqref{eq:modal-riccati}. It is real symmetric and satisfies
\eqref{eq:modal-impedance-bounds} with $\cA_n=A_n$.
\end{proposition}

\begin{proof}
The modal equation gives
$(QX_z'+R_nX_z)'=R_n^\top X_z'+T_nX_z$.
Integration by parts in \eqref{eq:polarized-modal} yields
\begin{equation}\label{eq:modal-green}
 B_n(X_z,Y)=-Y(0)^*(QA_n+R_n)z .
\end{equation}
The term at infinity vanishes because $Y$ is bounded and the
momentum decays by \cref{lem:stable-graph}. Taking $Y=X_w$
proves \eqref{eq:traction-matrix}. The form $B_n$ is Hermitian,
and $A_n,Q,R_n$ are real, so $Z_n$ is real symmetric.
For $Y(0)=z$, \eqref{eq:modal-green} implies
\[
 B_n(Y,Y)=z^*Z_nz+B_n(Y-X_z,Y-X_z).
\]
By \cref{lem:modal-trace-cost}, $c\nu_n I_3\le Z_n\le C\nu_n I_3$.
In particular $Z_n/\nu_n$ and its inverse are bounded uniformly
in $n$.

Substitution of $X_z$ into the modal equation at $s=0$ gives
\[
 QA_n^2+(R_n-R_n^\top)A_n-T_n=0 .
\]
Using \eqref{eq:traction-matrix} twice gives
\[
 T_n=-(Z_n+R_n^\top)A_n
     =(Z_n+R_n^\top)Q^{-1}(Z_n+R_n).
\]
The spectrum of $A_n$ lies in the open left half-plane. Conversely,
if $\widetilde Z$ is a stabilizing Hermitian solution, then
$\widetilde A=-Q^{-1}(\widetilde Z+R_n)$ satisfies the same
quadratic matrix equation. Thus $e^{s\widetilde A}z$ is a bounded
solution of \eqref{eq:modal-ode} with trace $z$. Uniqueness in
\cref{lem:stable-graph} gives $e^{s\widetilde A}z=X_z(s)$ for all
$z$. Differentiation at zero yields $\widetilde A=A_n$ and
$\widetilde Z=Z_n$.

Translation of $X_z$ gives $X_z(s+t)=X_{X_z(s)}(t)$, so
\begin{equation}\label{eq:modal-tail-identity}
 X_z(s)^*Z_nX_z(s)=\int_s^\infty d_n(X_z(t),X_z'(t))\,dt .
\end{equation}
Differentiating at zero and using \eqref{eq:modal-coercivity}
yields
\[
 -2\operatorname{Re}(z^*Z_nA_nz)
 =d_n(z,A_nz)\ge c\nu_n^2\abs z^2
 \ge c'\nu_n z^*Z_nz .
\]
This proves the dissipation estimate.
\end{proof}

\subsection{Spatial semigroups and generator}
\label{subsec:generation}

For the clamped problem, translation of a minimizing extension
determines the extension of its trace at the translated section.
Write $(\tau_sY)(t)=Y(s+t)$ and $S(s)F=\Tr(\tau_s\cE F)$.

\begin{proposition}\label{prop:clamped-translation}
On the clamped trace space $(\cT,q)$ the operators $S(s)$ form
a strongly continuous contraction semigroup satisfying
\eqref{eq:clamped-tail}. The generator has compact resolvent and
\begin{equation}\label{eq:clamped-domain}
 D(\cA)=\{F\in\cT:(\cE F)'\in\cW\},\qquad
 \cE\cA F=(\cE F)' .
\end{equation}
In particular $D(\cA)$ embeds continuously into $V$.
\end{proposition}

\begin{proof}
For $\Phi\in\cW_0$ extend $\Phi(\cdot-s)$ by zero on $(0,s)$.
The resulting field $\Phi_s$ belongs to $\cW_0$ because its
two traces at $s$ agree in $H$. Axial independence of
$\mathfrak b$ gives
$B(\tau_s\cE F,\Phi)=B(\cE F,\Phi_s)=0$. Uniqueness yields
\begin{equation}\label{eq:translation-extension}
 \cE S(s)F=\tau_s\cE F .
\end{equation}
Taking traces gives $S(0)=I$ and $S(t)S(s)=S(t+s)$.
Translations are strongly continuous on $\cW$ by continuity
of translations in $L^2(0,\infty;V)$ and $L^2(0,\infty;H)$
applied to the field and its derivative. The trace bound gives
strong continuity on $\cT$.

Put $U=\cE F$ and $b_U(t)=\mathfrak b((U(t),U'(t)),(U(t),U'(t)))$.
Equation \eqref{eq:translation-extension} gives
$e(s):=\norm{S(s)F}_Z^2=\int_s^\infty b_U(t)\,dt$.
For almost every $s$, $U(s)\in V$ and its value in $H$ agrees
with $S(s)F$. The embedding $V\hookrightarrow\cT$ follows by
lifting $v\in V$ to $e^{-t}v\in\cW$. Hence
\[
 e(s)\le C\norm{U(s)}_V^2\le C' b_U(s)=-C'e'(s)
 \quad\text{for almost every }s>0 .
\]
Absolute continuity gives \eqref{eq:clamped-tail} with
$\omega=1/(2C')$.

For $F\in D(\cA)$, \eqref{eq:translation-extension} implies
\[
 \frac{\tau_hU-U}{h}
 =\cE\left(\frac{S(h)F-F}{h}\right)\longrightarrow\cE\cA F
 \quad\text{in }\cW\quad(h\downarrow0).
\]
The distributional limit is $U'$. Conversely, if $U'\in\cW$,
the quotient equals $h^{-1}\int_0^h\tau_tU'\,dt$ in $\cW$,
as follows first in $L^2(0,\infty;H)$ by integration and then
by the continuous injection of $\cW$ into that space. Strong
continuity of translations gives convergence to $U'$ in $\cW$.
Taking traces proves \eqref{eq:clamped-domain}.

Now $U\in H^1(0,\infty;V)$ and its continuous $V$-valued
representative has entrance value $F$. The one-dimensional
trace inequality and \eqref{eq:clamped-domain} give
\[
 \norm F_V^2\le 2\norm U_{L^2(0,\infty;V)}
                  \norm{U'}_{L^2(0,\infty;V)}
 \le C\norm F_Z\norm{\cA F}_Z .
\]
The embedding $V\hookrightarrow\cT$ is compact by the spectral
description in \cref{prop:entrance-trace}. Indeed, in its
eigenbasis the squared trace norm of the tail after index $N$
is bounded by $C\lambda_{N+1}^{-1/2}\norm v_V^2$ for eigenvalues
ordered increasingly, and $\lambda_j\to\infty$.
For $\lambda>0$ the Laplace integral
$R_\lambda F=\int_0^\infty e^{-\lambda t}S(t)F\,dt$ converges
in $\cT$. Translating the integral and taking the difference
quotient gives $\cA R_\lambda F=\lambda R_\lambda F-F$.
For $F\in D(\cA)$ integration of
$(e^{-\lambda t}S(t)F)'=e^{-\lambda t}S(t)(\cA-\lambda I)F$
gives $R_\lambda(\lambda I-\cA)F=F$.
Thus $R_\lambda$ maps boundedly into the graph domain, whose
embedding into $\cT$ is compact.
\end{proof}

For the mixed problem we use the Fourier coefficients of
\cref{subsec:main-mixed}. With the Euclidean norm on each block,
Parseval's identity reads
\begin{equation}\label{eq:mixed-parseval-H}
 \norm F_{\cH}^2=L\abs{F_0}^2+\frac L2\sum_{n\ge1}\abs{F_n}^2 .
\end{equation}
By \cref{prop:stabilizing-impedance}, the positive blocks in
\eqref{eq:mixed-generator-blocks} coincide with $A_n$.
For the mean block, $\cA_0=-\beta(I_2-P_0)$, where $P_0$
is the mean block of $P$.

\begin{proposition}\label{prop:mixed-reconstruction}
For each $F\in\cH$ the coefficients
\begin{equation}\label{eq:solution-blocks}
 (S(s)F)_0=P_0F_0+e^{-\beta s}(I_2-P_0)F_0,\qquad
 (S(s)F)_n=e^{s\cA_n}F_n\quad(n\ge1)
\end{equation}
define the unique bounded solution of \cref{subsec:main-mixed}.
The family $S$ is a bounded $C_0$-semigroup on $\cH$ and
$PS(s)=S(s)P=P$. The solution has finite energy precisely
for $F\in\cT$, in which case it is the unique equilibrium of
\cref{def:weak-equilibrium} with trace $F$.
\end{proposition}

\begin{proof}
By \eqref{eq:modal-polynomial-bound},
$\sup_{s\ge0,n\ge1}\norm{e^{s\cA_n}}<\infty$.
The mean block is $e^{s\cA_0}$ since $P_0^2=P_0$.
Thus \eqref{eq:mixed-parseval-H} gives uniform boundedness on
$\cH$ and uniform convergence in $\cH$ of the Fourier truncations
on $[0,\infty)$ for each fixed $F$. Each truncation is continuous,
so $S(\cdot)F\in C_b([0,\infty);\cH)$ and $S(0)F=F$.
The matrix exponential law and the mean formula give the
semigroup and projection identities.

Let $0<\varepsilon<R$. For $s\in[\varepsilon,R]$,
\eqref{eq:modal-polynomial-bound} with $j=0,1$ yields
\[
 \nu_n\abs{X_n(s)}+\abs{X_n'(s)}
 \le C\nu_n e^{-\nu_n\varepsilon/2}\abs{F_n}
 \le C_\varepsilon\abs{F_n}.
\]
By Parseval's identity the truncations converge in
$H^1((\varepsilon,R)\times(0,L))^3$. Each finite sum satisfies
\eqref{eq:planar-equilibrium} by \eqref{eq:modal-ode} and the
mean equations. Its sine and cosine factors give
\eqref{eq:mixed-derivatives}, hence \eqref{eq:mixed}.
Integration by parts gives \eqref{eq:weak-equilibrium} for tests
supported away from the entrance. Strong $H^1$ convergence
preserves the essential trace and permits passage to the limit
in each term of the weak identity. Conversely, the coefficients
of any bounded solution satisfy the modal equations by the tests
in \cref{subsec:modes,subsec:zero-mode}. They are bounded and
continuous at zero with values $F_n$. Uniqueness follows from
\cref{lem:stable-graph,lem:mean-classification} and completeness
of the Fourier systems.

For the nonconstant modes, \eqref{eq:modal-tail-identity} at
$s=0$ and \eqref{eq:modal-impedance-bounds} give
\begin{equation}\label{eq:integrated-modal-control}
 \int_0^\infty
 \bigl(\abs{X_n'}^2+\nu_n^2\abs{X_n}^2\bigr)\,ds
 \asymp F_n^*Z_nF_n\asymp\nu_n\abs{F_n}^2 .
\end{equation}
If $F\in\cT$, the nonconstant series therefore converges in
$H^1(\Omega)^3$ by \eqref{eq:trace-fourier} and $\nu_n\ge\nu_1$.
The mean minus $PF$ decays as $e^{-\beta s}$, so
$U_F-PF\in H^1(\Omega)^3$. In particular the truncations converge
in $H^1(\Omega_R)^3$ for every $R$. Testing the finite sums against variations with
zero entrance trace and passing to the limit proves
\eqref{eq:weak-equilibrium} up to the entrance. Their limit has
trace $F$ and finite energy, since subtraction of $PF$ leaves
all strains unchanged.

Conversely, integrating \eqref{eq:slice-parseval} first over
$(\varepsilon,R)$ and then exhausting $(0,\infty)$ gives, by
nonnegativity and \eqref{eq:integrated-modal-control}, that
finite total energy requires $\sum_{n\ge1}\nu_n\abs{F_n}^2<\infty$.
This is exactly the remaining trace condition for $F\in\cH$.
Finally, every finite-energy equilibrium satisfies
$U-PF\in H^1(\Omega)^3$ by \eqref{eq:mixed-energy-class} and
\eqref{eq:mean-equilibrium}. Its difference from $PF$ belongs
to $H^1(0,\infty;\cH)$ and thus has a bounded continuous
representative. Uniqueness in the bounded class applies.
\end{proof}

The domain and spectrum of the mixed generator follow from the
two-sided estimate on the stable graph matrices.
\begin{proposition}\label{prop:mixed-domain-spectrum}
The generator of \eqref{eq:solution-blocks} has domain
$H_0^1(0,L)\times H^1(0,L)^2$ and acts by
$(\cA F)_n=\cA_nF_n$ for all $n\ge0$. Its graph norm is
equivalent to the product Sobolev norm. Its resolvent is compact,
its spectrum is \eqref{eq:mixed-spectrum}, and its spectral
projection at zero is $P$. At each eigenvalue the Jordan blocks
are precisely those of the contributing modes.
\end{proposition}

\begin{proof}
If the difference quotients converge in $\cH$, continuity of each
coefficient map identifies the limit coefficients as $\cA_nF_n$.
Conversely, suppose these coefficients define $G\in\cH$.
Integrating the finite-dimensional equations and comparing
coefficients gives $S(h)F-F=\int_0^h S(t)G\,dt$ in $\cH$.
Strong continuity yields $F\in D(\cA)$ and $\cA F=G$.
Consequently \eqref{eq:graph-modal-bounds} gives
\[
 \norm F_{\cH}^2+\norm{\cA F}_{\cH}^2
 \asymp \abs{F_0}^2+\sum_{n\ge1}(1+\nu_n^2)\abs{F_n}^2 .
\]
The sum is finite for the asserted Sobolev data by the derivative
coefficient identities used in \eqref{eq:slice-parseval}.
Conversely, finiteness makes the partial sums Cauchy in the
product $H^1$ norm, and continuity of the endpoint traces
preserves the zero values of the first component. This also
proves the graph norm equivalence.

Every modal eigenvalue is an eigenvalue of $\cA$ by extension
on a single mode. Let $\lambda$ lie outside the set in
\eqref{eq:mixed-spectrum}. By \eqref{eq:graph-modal-bounds},
\[
 \abs{(\lambda I_3-\cA_n)z}
 \ge(c\nu_n-\abs\lambda)\abs z
 \ge \tfrac12 c\nu_n\abs z
\]
for all sufficiently large $n$. The remaining blocks are
invertible by \cref{lem:stable-graph} and the mean formula.
The block inverses therefore map $\cH$ boundedly into $D(\cA)$
and give the two-sided inverse of $\lambda I-\cA$.
Their norms tend to zero, so finite truncations converge to this
resolvent in operator norm. This proves compactness and excludes
additional spectral points.

At a fixed eigenvalue only finitely many modes contribute, since
$\nu_n,s_n\to\infty$. For any integer $j\ge1$, the equation
$(\lambda I-\cA)^jF=0$ forces every coefficient outside those
modes to vanish. Conversely, finite sums of the corresponding
modal root vectors belong to every domain power. The generalized
eigenspace is therefore the direct sum of the modal generalized
eigenspaces, with their individual Jordan blocks. In particular,
a coincidence $s_n=\nu_m$ or $\beta=\nu_m$ adds a simple block
to the block of size two at $-\nu_m$.
For $0<\abs\lambda<\min\{\beta,\nu_1\}$ the mean resolvent is
\[
 (\lambda I_2-\cA_0)^{-1}
 =\lambda^{-1}P_0+(\lambda+\beta)^{-1}(I_2-P_0).
\]
On the positive modes the resolvent is holomorphic near zero
by the uniformly convergent Neumann expansion for
$\abs\lambda\sup_{n\ge1}\norm{\cA_n^{-1}}<1$.
The residue at zero is thus $P$.
\end{proof}

\section{Regularity and analyticity}\label{sec:regularity}

For clamped fields the conormal traction relates the numerical
range of the generator to the energy of a single slice. In the
mixed strip the modal impedances give an equivalent Hilbert norm
on $\cH$ after normalization by the transverse frequencies.
All sector estimates below refer to the complexified spaces.

\subsection{Generator-domain regularity}
\label{subsec:domain-regularity}

Assume \eqref{eq:slice-form-bounds} and use the clamped spaces
of \cref{subsec:spaces}. For $(v,p)\in V\times H$ define
$\mathcal P(v,p)\in H$ and $\ell(v,p)\in V^*$ by
\[
 (\mathcal P(v,p),z)_H=\mathfrak b((v,p),(0,z)),\qquad
 \ip{\ell(v,p),w}=\mathfrak b((v,p),(w,0))
\]
for $z\in H$ and $w\in V$. Both maps are bounded and linear
by the boundedness of $\mathfrak b$ and the Riesz representation
theorem. We identify $H$ with a subspace of the anti-dual $V^*$
through the $H$ inner product.

The trace of the axial momentum represents the impedance on
the generator domain.
\begin{lemma}\label{lem:clamped-conormal}
Let $F\in D(\cA)$ and $U=\cE F$. Then
\begin{equation}\label{eq:slice-regularity}
 U\in H^1(0,\infty;V),\qquad U'\in H^1(0,\infty;H),\qquad
 U(0)=F,\quad U'(0)=\cA F .
\end{equation}
The momentum $p_U=\mathcal P(U,U')$ belongs to $H^1(0,\infty;H)$
and satisfies
\begin{equation}\label{eq:conormal-representation}
 q(F,G)=-(p_U(0),G)_H\qquad(G\in\cT).
\end{equation}
\end{lemma}

\begin{proof}
By \eqref{eq:clamped-domain}, $U'=\cE\cA F\in\cW$.
Hence $U,U'\in L^2(0,\infty;V)$
and $U',U''\in L^2(0,\infty;H)$. The continuous representatives
in $V$ and $H$, respectively, have the traces in
\eqref{eq:slice-regularity}. Applying the bounded map $\mathcal P$
to $(U,U')\in H^1(0,\infty;V\times H)$ gives the asserted
regularity of $p_U$.

For $w\in V$ and $\varphi\in C_c^\infty(0,\infty)$, testing
\eqref{eq:clamped-variational} with $\varphi w$ gives
$p_U'=\ell(U,U')$ in $V^*$-valued distributions. Both sides
belong to $L^2(0,\infty;V^*)$, so the equality holds almost
everywhere. For any $\Phi\in\cW$ this implies
\[
 B(U,\Phi)=\int_0^\infty
 \bigl[(p_U',\Phi)_H+(p_U,\Phi')_H\bigr]\,ds
 =-(p_U(0),\Tr\Phi)_H .
\]
Indeed, the scalar product is integrable and has integrable
derivative, hence tends to zero at infinity. Taking $\Phi=\cE G$
proves \eqref{eq:conormal-representation}.
\end{proof}

For the planar energy, \eqref{eq:first-variation} identifies
$p_U$ with $(\sigma_{11},\sigma_{21},m_{31})^\top$.
The sign in \eqref{eq:conormal-representation} corresponds to
the outward normal $-e_1$ at the entrance.

\subsection{Sectoriality and analytic smoothing}
\label{subsec:analyticity}

We first estimate the numerical range in the clamped impedance
inner product. The continuity in \eqref{eq:slice-regularity}
permits differentiation of the tail energy at the entrance.

\begin{proposition}\label{prop:clamped-sector}
The clamped generator satisfies \eqref{eq:generator-dissipation}.
The operator $-\cA$ is maximally sectorial on $(\cT,q)$ with
semi-angle strictly less than $\pi/2$.
\end{proposition}

\begin{proof}
For $F\in D(\cA)$ the right derivative at zero of
$q(S(s)F,S(s)F)$ equals $2\operatorname{Re}q(\cA F,F)$.
On the other hand the integrand in \eqref{eq:clamped-tail}
is continuous at zero by \cref{lem:clamped-conormal}. Hence
\begin{equation}\label{eq:clamped-real-part}
 -2\operatorname{Re}q(\cA F,F)
 =\mathfrak b((F,\cA F),(F,\cA F))
 \ge c_0(\norm F_V^2+\norm{\cA F}_H^2).
\end{equation}
hermitian property together with \eqref{eq:conormal-representation} give
\[
 \abs{q(\cA F,F)}
 =\abs{(\mathcal P(F,\cA F),\cA F)_H}
 \le C(\norm F_V^2+\norm{\cA F}_H^2).
\]
Combining these estimates proves \eqref{eq:generator-dissipation}.
Thus $-\cA$ is accretive and its numerical range lies in a closed
sector of semi-angle $\arctan K<\pi/2$ about the positive real
axis. Surjectivity of $\lambda I-\cA$ for $\lambda>0$ follows
from \cref{prop:clamped-translation}. This gives maximal
accretivity and hence maximal sectoriality.
\end{proof}

For the mixed problem assume \cref{ass:moduli}. On the mean
coefficients we use the decomposition defined by $P_0$ in
\cref{subsec:zero-mode}. On the nonconstant modes the bounds
\eqref{eq:modal-impedance-bounds} determine the normalization.

\begin{proposition}\label{prop:mixed-sector}
On $\cH$ the inner product
\begin{equation}\label{eq:normalized-impedance}
\begin{aligned}
 (F,G)_*
 ={}&L\bigl[(P_0F_0,P_0G_0)_{\C^2}
 +((I_2-P_0)F_0,(I_2-P_0)G_0)_{\C^2}\bigr]\\
 &+\frac L2\sum_{n\ge1}\nu_n^{-1}G_n^*Z_nF_n
\end{aligned}
\end{equation}
induces a norm equivalent to $\norm{\cdot}_{\cH}$.
In this inner product $P$ is orthogonal and $-\cA$ is maximally
sectorial with semi-angle strictly less than $\pi/2$.
\end{proposition}

\begin{proof}
For $z\in\C^2$ the sum $\abs{P_0z}^2+\abs{(I_2-P_0)z}^2$
is bounded below by $\abs z^2/2$ and above by
$(\norm{P_0}^2+\norm{I_2-P_0}^2)\abs z^2$.
The norm comparison follows from \eqref{eq:mixed-parseval-H}
and \eqref{eq:modal-impedance-bounds}. Since $P_0^2=P_0$,
the two mean subspaces are orthogonal for \eqref{eq:normalized-impedance}.
The mean contribution to $(-\cA F,F)_*$ is exactly
$L\beta\abs{(I_2-P_0)F_0}^2$.

For $n\ge1$ put $H_n=Z_n/\nu_n$. By
\eqref{eq:modal-impedance-bounds} and \eqref{eq:graph-modal-bounds},
\[
 -\operatorname{Re}(z^*H_n\cA_nz)\ge c\nu_n\abs z^2,\qquad
 \abs{z^*H_n\cA_nz}\le C\nu_n\abs z^2 .
\]
Both constants are independent of $n$. For $F\in D(\cA)$,
$\sum_{n\ge1}\nu_n\abs{F_n}^2<\infty$ by
\cref{prop:mixed-domain-spectrum}. Summation gives
\[
 \abs{\operatorname{Im}(-\cA F,F)_*}
 \le (C/c)\operatorname{Re}(-\cA F,F)_*,\qquad
 \operatorname{Re}(-\cA F,F)_*\ge0 .
\]
The range of $\lambda I-\cA$ is $\cH$ for every $\lambda>0$
by \eqref{eq:mixed-spectrum}. Equivalence of norms preserves
the domain, closedness and density of the generator. Thus
$-\cA$ is maximally sectorial in the stated inner product.
\end{proof}

The two sector estimates yield the same axial smoothing bounds
in their respective state spaces.
\begin{corollary}\label{cor:analytic-smoothing}
Let $\mathcal X=(\cT,q)$ in the clamped problem and
$\mathcal X=\cH$ with its original norm in the mixed problem.
In each case $S$ extends to a bounded holomorphic semigroup on
a sector $\{z\ne0:\abs{\arg z}<\theta\}$ for some $\theta>0$.
For every integer $j\ge1$ and $s>0$,
\begin{equation}\label{eq:axial-smoothing}
 S(s)\mathcal X\subset D(\cA^j),\qquad
 S^{(j)}(s)=\cA^jS(s),\qquad
 \norm{\cA^jS(s)}_{\mathcal L(\mathcal X)}
 \le M j!(\rho s)^{-j}
\end{equation}
for constants $M\ge1$, $\rho>0$ independent of $j,s$.
\end{corollary}

\begin{proof}
Kato's generation theorem for $m$-sectorial operators
\cite[Chap.~IX, Theorem~1.24]{Kato} applies to
\cref{prop:clamped-sector,prop:mixed-sector}. For semi-angle
$\alpha<\pi/2$ it gives a contractive holomorphic extension
on $\abs{\arg z}<\pi/2-\alpha$ in the corresponding inner
product. On the positive axis uniqueness of the generated
semigroup identifies this extension with the operators of
\cref{subsec:generation}. In the mixed case norm equivalence
gives a uniform bound $M$ in the original norm.

Choose $0<\theta<\pi/2-\alpha$ and $0<\rho<\sin\theta$.
Cauchy's formula on $\abs{z-s}=\rho s$ gives the bound in
\eqref{eq:axial-smoothing} for $S^{(j)}(s)$. Differentiating
$S(h)S(s)=S(s+h)$ in $s$ gives
$S(h)S^{(k)}(s)=S^{(k)}(s+h)$ for $k\ge0$.
Taking the difference quotient in $h$ at zero on each vector
shows that $S^{(k)}(s)\mathcal X\subset D(\cA)$ and
$\cA S^{(k)}(s)=S^{(k+1)}(s)$. Induction proves the remaining
assertions.
\end{proof}

Together with \cref{prop:minimum-extension,prop:clamped-translation},
the clamped estimates prove \cref{thm:clamped-semigroup}.
For the mixed strip, \cref{prop:stabilizing-impedance,prop:mixed-reconstruction,prop:mixed-domain-spectrum}
and \cref{cor:analytic-smoothing} prove \cref{thm:mixed-generator}.

\subsubsection*{Comparison with elliptic pencil factorization}
For the clamped planar strip let $T$ be the positive self-adjoint
operator in $H$ associated with the closed form
$t(v,w)=\mathfrak b((v,0),(w,0))$ on $V$.
By \eqref{eq:slice-form-bounds} and the representation theorems
for closed positive forms \cite[Chap.~VI, Theorems~2.1 and~2.23]{Kato},
$T$ is bounded below by a positive
constant, $D(T^{1/2})=V$ and $\norm{T^{1/2}v}_H\asymp\norm v_V$.
The embedding $V\hookrightarrow H$ is compact.
The axial momentum is 
\begin{align}\mathcal P(v,p)=Qp+Cv,\notag
\end{align} where
\[
 Cv=(\lambda_e\partial_2v_2,\,
       (\mu_e-\mu_c)\partial_2v_1-2\mu_cv_3,\,0)^\top .
\]
Here $C$ acts in $H$ with domain $V$. Integration by parts
using the zero lateral traces gives $V\subset D(C^*)$ and
\[
 C^*v=\bigl(-(\mu_e-\mu_c)\partial_2v_2,\,
             -\lambda_e\partial_2v_1,\,-2\mu_cv_2\bigr)^\top
 \qquad(v\in V).
\]
In particular $G=i(C-C^*)|_V$ is symmetric and bounded from
$V$ to $H$. With the convention $i\partial_1$ for the axial
operator, the pencil is
\[
 \mathcal L_{\rm ax}(\lambda)=\lambda^2 Q+\lambda G+T,
 \quad\text{on }D(T).
\]
For real $\lambda$ and $v\in D(T)$,
\[
 (\mathcal L_{\rm ax}(\lambda)v,v)_H
 =\mathfrak b((v,-i\lambda v),(v,-i\lambda v))
 \ge c\bigl(\lambda^2\norm v_H^2+\norm{T^{1/2}v}_H^2\bigr).
\]
With $T$ as reference operator the constant term has zero
perturbation. The displayed inequality gives uniform positivity
in the sense of \cite[Sect.~12.1, Definition~12.2]{Shkalikov}.
The scale in that reference is $D(T^{\theta/2})$. At $\theta=0$
it is $H$, and at $\theta=1/2$ the spectral theorem gives
\[
 D(T^{1/4})=(H,D(T^{1/2}))_{1/2,2}=\cT,
\]
with equivalent norms. In particular the half-line solution
space is $\cW$. Testing $\mathcal L_{\rm ax}(i\partial_1)U=0$ against
smooth compactly supported $V$-valued functions and integrating
the axial derivatives by parts gives $B(U,\Phi)=0$. These tests
are dense in $\cW_0$ by zero extension, translation away from the
entrance, truncation and mollification in the axial variable.
The generalized solution of \cite[Sect.~12.3, Lemma~12.2]{Shkalikov}
therefore coincides with $\cE F$ by uniqueness. The holomorphic
semigroups of \cite[Sect.~12.3, Theorem~12.1(b)]{Shkalikov}
give $S(s)$ on $\cT$ and its consistent extension to $H$.

The abstract assumption \eqref{eq:slice-form-bounds} alone
does not imply the domain inclusion for the mixed coefficient.
Indeed, choose a linear functional $\Lambda$ continuous on $V$ but
unbounded in the $H$ norm, and $e\in V$ with $\norm e_H=1$.
On the strip one may take $\Lambda(v)=v_1(L/2)$ by the
one-dimensional Sobolev embedding and test it on triangular
functions of height one with support shrinking to $L/2$. For $Cv=\Lambda(v)e$,
the Hermitian form with diagonal
\[
 \norm v_V^2+\norm p_H^2+
 2\varepsilon\operatorname{Re}(Cv,p)_H.
\]
satisfies \eqref{eq:slice-form-bounds} when
$0<\varepsilon\norm C_{\mathcal L(V,H)}<1$, but
$e\notin D(C^*)$ since $(Cv,e)_H=\Lambda(v)$.
In particular the skew form evaluated at $(v,e)$ contains
$\Lambda(v)-(v,Ce)_H$, which is unbounded in the $H$ norm of $v$.
Thus the linear coefficient cannot be represented by a symmetric
operator on $H$ with domain containing $V$. For the cross term
the variational proof needs only boundedness of $C:V\to H$.

\subsection{Boundary regularity and backward uniqueness}
\label{subsec:backward-uniqueness}

For clamped data, \eqref{eq:axial-smoothing} and the embedding
$D(\cA)\hookrightarrow V$ imply that every axial derivative
$\partial_s^j S(s)F$, $j\ge0$, belongs to $H_0^1(\Sigma)^k$
for $s>0$. The mixed strip admits a more explicit description
through its transverse Fourier basis.

\begin{proposition}\label{prop:mixed-domain-powers}
For each integer $j\ge1$ the mixed generator satisfies
\begin{equation}\label{eq:mixed-powers}
 D(\cA^j)=\left\{F\in\cH:
 \sum_{n\ge1}\nu_n^{2j}\abs{F_n}^2<\infty\right\}.
\end{equation}
This space consists of triples in $H^j(0,L)^3$ satisfying
\begin{equation}\label{eq:parity-traces}
 \begin{aligned}
 f^{(r)}(0)=f^{(r)}(L)&=0 &&(0\le r<j,\ r\ \mathrm{even}),\\
 g^{(r)}(0)=g^{(r)}(L)=h^{(r)}(0)=h^{(r)}(L)&=0
 &&(0\le r<j,\ r\ \mathrm{odd}).
 \end{aligned}
\end{equation}
The graph norm of $\cA^j$ is equivalent to the product $H^j$ norm.
\end{proposition}

\begin{proof}
Iterating \eqref{eq:graph-modal-bounds} gives
$c^j\nu_n^j\abs z\le\abs{\cA_n^jz}\le C^j\nu_n^j\abs z$.
The summability condition in \eqref{eq:mixed-powers} therefore
controls every lower power since $\nu_n\ge\nu_1>0$. The mean
block is bounded. Successive application of the domain criterion
in \cref{prop:mixed-domain-spectrum} proves \eqref{eq:mixed-powers}
and gives the squared graph norm up to equivalence as
$\abs{F_0}^2+\sum_{n\ge1}(1+\nu_n^{2j})\abs{F_n}^2$.

Under this condition the Fourier truncations are Cauchy in
$H^j(0,L)^3$ by orthogonality after each differentiation. They
satisfy \eqref{eq:parity-traces}, and the endpoint evaluations of
derivatives through order $j-1$ are continuous on $H^j(0,L)$.
Conversely, extend $f$ oddly and $g,h$ evenly to $(-L,L)$ and
then periodically with period $2L$. At $0$ and at the periodic
junction, derivatives of orders below $j$ agree from both sides
precisely under \eqref{eq:parity-traces}. Integration by parts
on the two intervals therefore introduces no point masses in
weak derivatives through order $j$. The extensions belong to
periodic $H^j$, and Parseval's identity for their $j$th derivatives
gives the required summability. The same identities for orders
zero through $j$ yield the norm comparison.
\end{proof}

In particular $D(\cA^2)$ imposes $f=0$ and $g'=h'=0$ at both
endpoints on triples in $H^2(0,L)^3$. For $s>0$ every mixed
solution belongs to this domain by \cref{cor:analytic-smoothing}.
Moreover $s\mapsto S(s)F$ is smooth into each $D(\cA^j)$ with
its graph norm, since both $S(s)F$ and $\cA^jS(s)F=S^{(j)}(s)F$
are smooth in $\cH$. The embedding $H^2(0,L)\hookrightarrow
C^1([0,L])$ gives the lateral conditions
\eqref{eq:mixed-derivatives} pointwise. Differentiating the
zero endpoint values of $u_1$ in $s$ gives $\partial_1u_1=0$
there. Thus \eqref{eq:constitutive-stresses} yields
$\sigma_{22}=m_{32}=0$ on both open sides. No endpoint values
of the entrance data are required for this conclusion.

Equality of the full traces on one cross-section determines
the entrance data in either solution class.
\begin{corollary}[Backward uniqueness]\label{cor:backward-uniqueness}
Let $\mathcal X$ be as in \cref{cor:analytic-smoothing}.
If $F,G\in\mathcal X$ and $S(s_0)F=S(s_0)G$ for some $s_0>0$,
then $F=G$. In the mixed strip, if $S(s_0)(F-G)$ is a rigid
translation, then $F-G=S(s_0)(F-G)$.
\end{corollary}

\begin{proof}
We use the injectivity argument of Christensen and Johnsen
\cite[Proposition~1]{ChristensenJohnsen2018}. The semigroup law gives $S(s)(F-G)=0$ for
all $s\ge s_0$. For every continuous linear functional $\ell$
on $\mathcal X$, the holomorphic function
$z\mapsto\ell(S(z)(F-G))$ vanishes on this interval and hence
throughout the sector by the identity theorem. Strong continuity
at zero gives $\ell(F-G)=0$ for every $\ell$, proving equality.
For the last assertion set $G_{\rm rig}=S(s_0)(F-G)\in\operatorname{ran}P$.
Since $S(s_0)G_{\rm rig}=G_{\rm rig}$, injectivity gives $F-G=G_{\rm rig}$.
\end{proof}

\section{Spatial asymptotics and sharp decay}
\label{sec:spatial-asymptotics}

The lateral constraints determine the limiting displacement. In the
mixed strip the rate of convergence to this limit depends on the
decaying mean and the first nonconstant transverse mode. We write
$s=x_1$ and keep the constitutive parameters and the cross-section fixed in all
norm comparisons.

\subsection{Exponential stability and rigid translations}
\label{subsec:stability}

For the clamped problem, \eqref{eq:clamped-tail} gives
$\norm{S(s)F}_Z\le e^{-\omega s}\norm F_Z$ for $F\in\cT$.
In particular, for the planar clamped equilibrium,
\begin{equation}\label{eq:clamped-energy-decay}
 E_{U_F}(s)=\tfrac12\norm{S(s)F}_Z^2
 \le e^{-2\omega s}E_{U_F}(0).
\end{equation}
Here $\omega$ is the positive constant obtained in
\cref{prop:clamped-translation}. Its optimal value is not needed
below.

We now impose \eqref{eq:mixed} under \cref{ass:moduli}. For every
$F\in\cH$, \eqref{eq:solution-blocks} gives $P_0X_0(s)=P_0F_0$
since $P_0(I_2-P_0)=0$. In physical variables,
$\bar u_2(s)+q_0\bar\vartheta_3(s)=g_0+q_0h_0$.
Constant transverse translations are stationary, so
\[
 P^2=P,\qquad PS(s)=S(s)P=P,\qquad
 \operatorname{ran}P=\{(0,c,0)^\top:c\in\C\}.
\]
On $\cT$ the uniform block bound in \eqref{eq:modal-polynomial-bound}
controls the weighted Fourier tails in \eqref{eq:trace-fourier}
uniformly for $s\ge0$. Continuity of the finite sums therefore
gives strong continuity on $\cT$ as well.
For either space $\mathcal X$, the restriction of $S$ to
$\mathcal X\cap\ker P$ is a semigroup with identity at $s=0$.
On the full space $S(s)-P=S(s)(I-P)$ has value $I-P$ at zero.

In the norm \eqref{eq:normalized-impedance} this restriction is
exponentially stable. In fact, for $X_n(s)=e^{s\cA_n}F_n$,
\eqref{eq:modal-impedance-bounds} gives
\[
 \frac{d}{ds}(X_n^*Z_nX_n)
 =2\operatorname{Re}(X_n^*Z_n\cA_nX_n)
 \le -2c\nu_n X_n^*Z_nX_n .
\]
Integrating before summation and using \eqref{eq:solution-blocks}
for the mean yields
\begin{equation}\label{eq:mixed-preliminary-decay}
 \norm{S(s)F-PF}_*
 \le e^{-\min\{\beta,c\nu_1\}s}\norm{F-PF}_*
 \qquad(F\in\cH).
\end{equation}
In particular $U_F(s)$ converges in $\cH$ to $PF$. Decay to zero
holds precisely for $g_0+q_0h_0=0$.

\subsection{Optimal geometric and material decay regimes}
\label{subsec:sharp-decay}

Recall that $a=2\mu_e+\lambda_e$, $b=\mu_e+\mu_c$,
$\beta^2=\delta=4\mu_e\mu_c/(b\kappa)$ and $\nu_n=n\pi/L$.
The two candidate exponents are $\beta$ and $\nu_1$. The
first-mode estimate in \eqref{eq:sharp-positive-modes} also
determines whether the smaller exponent is attained.

\begin{proof}[Proof of \cref{thm:sharp-decay}]
The Fourier subspaces are orthogonal in $\cH$. By
\eqref{eq:mixed-parseval-H} and \eqref{eq:solution-blocks},
\begin{equation}\label{eq:decay-block-norm}
 \norm{S(s)-P}_{\mathcal L(\cH)}
 =\max\left\{
 e^{-\beta s}\norm{I_2-P_0},\
 \norm{e^{s\cA_1}},\
 \sup_{n\ge2}\norm{e^{s\cA_n}}
 \right\}.
\end{equation}
The upper bound follows by summing the squared block estimates.
Testing on each individual subspace gives the reverse inequality.
Since $(I_2-P_0)(g_0,h_0)^\top=(-q_0h_0,h_0)^\top$,
$\norm{I_2-P_0}=\sqrt{1+q_0^2}$. By
\cref{prop:stabilizing-impedance}, $\cA_n=A_n$ for $n\ge1$.
Consequently \eqref{eq:sharp-positive-modes} gives
\begin{equation}\label{eq:two-scale-comparison}
 \norm{S(s)-P}_{\mathcal L(\cH)}
 \asymp \max\{e^{-\beta s},(1+\nu_1s)e^{-\nu_1s}\}
 \qquad(s\ge0).
\end{equation}

By \cref{lem:stable-graph}, $\mathcal N_1^2=0$ and $\mathcal N_1\ne0$. Hence
\begin{equation}\label{eq:first-block-expansion}
 e^{s\cA_1}F_1=e^{-\nu_1s}(\Pi_1F_1+s\mathcal N_1F_1)
                +e^{-s_1s}(I_3-\Pi_1)F_1 .
\end{equation}
For $\beta<\nu_1$, the mean block of $(S(s)-P)/D(s)$ equals
$I_2-P_0$, and the first positive block tends to zero since
$(1+\nu_1s)e^{-(\nu_1-\beta)s}\to0$. For $\beta\ge\nu_1$ the
normalized mean is $O((1+\nu_1s)^{-1})$. Dividing
\eqref{eq:first-block-expansion} by $D(s)$ gives convergence of
the first positive block to $\mathcal N_1/\nu_1$ in matrix norm.
In both cases the supremum of the remaining normalized block
norms is $O(e^{-\nu_1s/2})$ by \eqref{eq:sharp-positive-modes}.
Orthogonality proves operator-norm convergence to $K_\infty$.
Both $I_2-P_0$ and $\mathcal N_1$ have rank one. Their norms give
the asserted constants, since the Fourier weight in each block
is the same on the input and output. The uniform two-sided bound
\eqref{eq:sharp-operator-decay} follows from
\eqref{eq:two-scale-comparison}, using boundedness of
$(1+\nu_1s)e^{-(\nu_1-\beta)s}$ when $\beta<\nu_1$.

Put $\omega_*=\min\{\beta,\nu_1\}$. For $\omega<\omega_*$ the
upper estimate gives a finite supremum of
$e^{\omega s}\norm{S(s)-P}_{\mathcal L(\cH)}$ over $s\ge0$.
For $\omega>\omega_*$ the lower estimate makes this supremum
infinite. At $\omega=\omega_*$ the weighted norm is comparable
to $1$ if $\beta<\nu_1$ and to $1+\nu_1s$ otherwise.
\end{proof}

For fixed entrance data and $\beta\ge\nu_1$ the operator
limit and \eqref{eq:mixed-parseval-H} give
\begin{equation}\label{eq:individual-jordan-limit}
 \lim_{s\to\infty}\frac{e^{\nu_1s}}{s}
 \norm{S(s)F-PF}_{\cH}
 =\sqrt{L/2}\,\abs{\mathcal N_1F_1}.
\end{equation}
Together with \eqref{eq:first-block-expansion} and the
higher-mode estimate in \eqref{eq:sharp-positive-modes}, this gives
$\norm{S(s)F-PF}_{\cH}=O(e^{-\nu_1s})$ if and only if
$\mathcal N_1F_1=0$. For $\beta<\nu_1$ the mean block gives
\[
 \lim_{s\to\infty}e^{\beta s}\norm{S(s)F-PF}_{\cH}
 =\sqrt{L(1+q_0^2)}\,\abs{h_0}.
\]

\subsection{Tail energy and parameter dependence}
\label{subsec:tail-energy}

The physical energy assigns zero cost to a constant transverse
translation. Its value on the remaining components is determined
by the unnormalised modal impedances.

\begin{proof}[Proof of \cref{thm:tail-energy}]
By \cref{prop:mixed-reconstruction}, finite total energy is
equivalent to $F\in\cT$. In that case the equilibrium is unique
and $U_F-PF\in H^1(\Omega)^3$. Fix such an $F$. Integrating
\eqref{eq:slice-parseval} on $(s,\infty)$ and using Tonelli's
theorem for the nonnegative modal densities gives
\[
 E_{U_F}(s)=\frac L2\int_s^\infty d_0(t)\,dt+
 \frac L4\sum_{n\ge1}\int_s^\infty
 d_n(X_n(t),X_n'(t))\,dt .
\]
The identities \eqref{eq:mean-square} and \eqref{eq:mean-equilibrium} give
\[ d_0(t)=2\kappa\beta^2\abs{h_0}^2e^{-2\beta t}. \]
The nonconstant integrals equal $X_n(s)^*Z_nX_n(s)$ by
\eqref{eq:modal-tail-identity}. This proves \eqref{eq:physical-tail}
with the factors $L/2$ and $L/4$ corresponding to the two Fourier
normalizations.

For fixed $L$ and the constitutive parameters, \eqref{eq:modal-impedance-bounds}
now gives
\begin{equation}\label{eq:tail-coefficient-comparison}
 E_{U_F}(s)\asymp
 \abs{h_0}^2e^{-2\beta s}+\sum_{n\ge1}\nu_n\abs{X_n(s)}^2 .
\end{equation}
Since the mean is finite and the series converges,
$S(s)F\in\cT$ by \eqref{eq:trace-fourier}. Subtracting a rigid
translation changes only the displacement mean. Minimizing the
Fourier norm in \eqref{eq:trace-fourier} over this mean gives
the right-hand side of \eqref{eq:tail-coefficient-comparison}.
For the second equivalence in \eqref{eq:energy-trace-equivalence}
use $PS(s)F=PF$ and
\[
 \inf_{G\in\operatorname{ran}P}\norm{Y-G}_{\cT}
 \le\norm{(I-P)Y}_{\cT}
 \le\norm{I-P}_{\mathcal L(\cT)}
       \inf_{G\in\operatorname{ran}P}\norm{Y-G}_{\cT}.
\]
The last inequality follows from $(I-P)G=0$ on $\operatorname{ran}P$.

To compute the largest relative tail energy, let
$\norm z_{Z_n}^2=z^*Z_nz$ and denote the induced matrix norm
by $\norm{\cdot}_{Z_n}$. Then
\begin{equation}\label{eq:relative-energy-blocks}
 \mathcal R(s)
 =\max\left\{e^{-2\beta s},
       \sup_{n\ge1}\norm{e^{s\cA_n}}_{Z_n}^2\right\}.
\end{equation}
Equation \eqref{eq:physical-tail} bounds each contribution at $s$
by its initial value times the corresponding factor. Conversely,
a nonzero constant microrotation with all nonconstant coefficients
zero realizes the mean factor. Data supported on a single positive
mode belong to $\cT$ and realize the squared matrix norm by
maximization on its unit sphere. Taking the supremum over the
modes proves equality.

By \eqref{eq:modal-impedance-bounds} the condition numbers of
$Z_n$ are bounded uniformly in $n$. Thus
$\norm M_{Z_n}\asymp\norm M$ for every $3\times3$ matrix $M$,
with constants independent of $M,n$. Substitution of
\eqref{eq:sharp-positive-modes} into \eqref{eq:relative-energy-blocks}
gives
\[
 \mathcal R(s)
 \asymp \max\{e^{-2\beta s},(1+\nu_1s)^2e^{-2\nu_1s}\}
 \asymp D(s)^2 .
\]
For the exact limit divide \eqref{eq:relative-energy-blocks}
by $D(s)^2$. The mean term tends to $1$ if $\beta<\nu_1$ and
to zero otherwise. Uniform norm equivalence and
\eqref{eq:sharp-positive-modes} bound the normalized supremum
over $n\ge2$ by $Ce^{-\nu_1s}$. In the first block the normalized
matrix converges in the $Z_1$ norm to zero for $\beta<\nu_1$
and to $\mathcal N_1/\nu_1$ otherwise. Taking the maximum proves
the asserted limit.
\end{proof}

The corresponding estimate in the full mixed trace norm is
\begin{equation}\label{eq:sharp-trace-operator}
 \norm{S(s)-P}_{\mathcal L(\cT)}\asymp D(s).
\end{equation}
Applying \eqref{eq:energy-trace-equivalence} at $s$ and at zero
bounds the squared norm of $(S(s)-P)F$ by
$CD(s)^2\norm{(I-P)F}_{\cT}^2$. Conversely, the relative energy
quotient is unchanged on replacing $F$ by $(I-P)F$, by
\eqref{eq:physical-tail}. On $\cT\cap\ker P$ its supremum is
bounded above by $C\norm{S(s)-P}_{\mathcal L(\cT)}^2$ by
\eqref{eq:energy-trace-equivalence}. The lower bound in
\eqref{eq:sharp-tail-decay} gives the reverse estimate in
\eqref{eq:sharp-trace-operator}. In particular the optimal
exponential exponent for the relative energy is $2\omega_*$,
attained precisely when $\beta<\nu_1$.

The dependence on the width and the curvature coefficient follows
from the two lengths
\[
 \nu_1^{-1}=\frac L\pi,\qquad
 \beta^{-1}=\sqrt{\frac{b\kappa}{4\mu_e\mu_c}}
            =\frac{L_c}{2}\sqrt{\frac{b\gamma}{\mu_c}} .
\]
The larger length equals $\omega_*^{-1}$. At fixed constitutive pararmeters the
transition occurs at $L=\pi/\beta$. For $L<\pi/\beta$ the
decaying mean determines the uniform rate. For $L\ge\pi/\beta$
the first transverse mode determines the polynomial prefactor.

\begin{figure}[htbp]
\centering
\includegraphics[width=.75\linewidth]{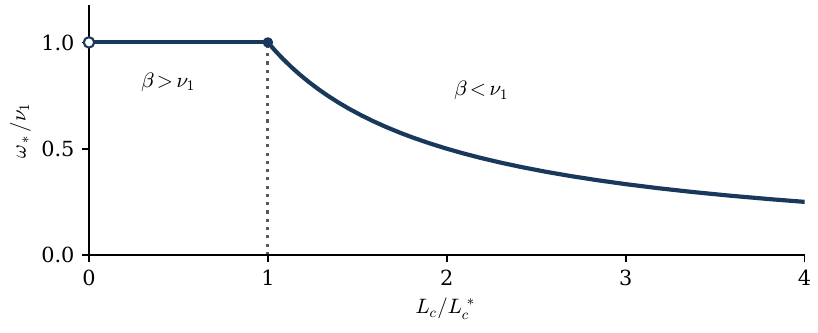}
\caption{Optimal spatial exponent for the mixed strip.
The endpoint exponent is attained only for $L_c>L_c^*$.
The open circle denotes the limit as $L_c\downarrow0$.}
\label{fig:rate}
\end{figure}

At fixed $L,\mu_e,\mu_c,\gamma$, the critical curvature
length is $L_c^*=(2L/\pi)\sqrt{\mu_c/(b\gamma)}$.
Figure~\ref{fig:rate} plots the exact exponent
$\omega_*/\nu_1=\min\{1,L_c^*/L_c\}$.

The constants in the estimates depend on the choice of state
norm. In the original $\cH$ norm, \eqref{eq:mixed-parseval-H}
and the mean projection give
\[
 \norm P_{\mathcal L(\cH)}
 =\norm{I-P}_{\mathcal L(\cH)}
 =\sqrt{1+q_0^2},\qquad
 q_0=\sqrt{\frac{\mu_c\kappa}{b\mu_e}}
     =L_c\sqrt{\frac{\mu_c\gamma}{b}} .
\]
Here $P_0$ is the row functional $(1,q_0)$ followed by
inclusion into the first coordinate, and $I-P$ acts as the
identity on every nonconstant mode. With $L,\mu_e,\lambda_e,
\mu_c,\gamma$ fixed, $L_c\to\infty$ gives $\beta\to0$ and
$q_0\to\infty$. Already at $s=0$, the upper constant in
\eqref{eq:sharp-operator-decay} must be at least
$\sqrt{1+q_0^2}$. As $L_c\downarrow0$, $q_0\to0$ and
$\beta\to\infty$, so $\omega_*=\pi/L$ for sufficiently small
$L_c$. If instead $\mu_c\downarrow0$ with $L,\mu_e,\lambda_e$
and $\kappa$ fixed, both $q_0$ and $\beta$ tend to zero.
In this case \eqref{eq:decay-block-norm} precludes any common
positive exponential rate. The endpoint values $\kappa=0$ and
$\mu_c=0$ lie outside \cref{ass:moduli}.

The loss of the pure exponential bound at equality can be
quantified from the first transverse mode. Fix $L,\mu_e,\lambda_e$
and $\mu_c$ and vary $\kappa$. Write
$\kappa_* = 4\mu_e\mu_c/(b\nu_1^2)$ and use a subscript
$\mathrm{crit}$ for evaluation at $\kappa=\kappa_*$.
For $\kappa>\kappa_*$ put $d=\nu_1-\beta>0$.

\begin{proposition}[Optimal constants near the critical length]
\label{prop:critical-cost}
As $\kappa\downarrow\kappa_*$,
\begin{align}
 d\sup_{s\ge0} e^{\beta s}\norm{S(s)-P}_{\mathcal L(\cH)}
 &\longrightarrow \frac{\norm{\mathcal N_{1,\mathrm{crit}}}}{\mathrm e},
 \label{eq:critical-state}\\
 d^2\sup_{s\ge0} e^{2\beta s}\mathcal R(s)
 &\longrightarrow
 \frac{\norm{\mathcal N_{1,\mathrm{crit}}}_{Z_{1,\mathrm{crit}}}^2}
      {\mathrm e^2}.
 \label{eq:critical-energy}
\end{align}
\end{proposition}

\begin{proof}
Restrict $\kappa$ to $[\kappa_*,2\kappa_*]$.
The basis $(v,w,v_{\mathrm{s}})$ of Appendix~\ref{app:modal-algebra}
depends continuously on $\kappa$ and is invertible throughout
this interval. In this basis the matrices $\Pi_1$ and
$\mathcal N_1$ are constant and $\cA_1$ depends continuously
on $s_1$. Thus these three matrices are continuous in the fixed
coordinates, as is $Z_1=-Q\cA_1-R_1$. Its smallest eigenvalue
has a positive minimum. In particular the induced norm of
$\mathcal N_1$ is continuous, since it equals the Euclidean
operator norm of $Z_1^{1/2}\mathcal N_1 Z_1^{-1/2}$.

The high-mode estimates are uniform on the same interval.
The energies in \eqref{eq:modal-strains} are bounded
between their values at the two endpoints. Hence the coercivity
and minimum-cost constants of \cref{lem:modal-trace-cost} and
the bounds on $Z_n/\nu_n$ and its inverse are uniform.
The estimates for $Q^{-1}$, $R_n/\nu_n$ and $T_n/\nu_n^2$
in the proof of \cref{prop:uniform-modal} are uniform as well.
The derivative estimate and Schur expansion there give
\[
 \sup_{n\ge2}\left(\norm{e^{s\cA_n}}+
       \norm{e^{s\cA_n}}_{Z_n}\right)\le C e^{-3\nu_1s/2},
 \qquad(s\ge0),
\]
with $C$ independent of $\kappa$. After multiplication by
$e^{\beta s}$ these terms and both mean factors in
\eqref{eq:decay-block-norm} and the square root of
\eqref{eq:relative-energy-blocks} remain bounded.

In either the Euclidean or the $Z_1$ operator norm, denoted here
by $\norm{\cdot}_{\diamond}$, \eqref{eq:first-block-expansion} gives
\[
 \norm{e^{\beta s}e^{s\cA_1}-s e^{-ds}\mathcal N_1}_{\diamond}
 \le e^{-ds}\norm{\Pi_1}_{\diamond}
 +e^{-(s_1-\beta)s}\norm{I_3-\Pi_1}_{\diamond}\le C .
\]
The reverse triangle inequality and
$\sup_{s\ge0}s e^{-ds}=1/(\mathrm e d)$ imply
\[
 \left|d\sup_{s\ge0}e^{\beta s}\norm{e^{s\cA_1}}_{\diamond}
       -\mathrm e^{-1}\norm{\mathcal N_1}_{\diamond}\right|\le Cd .
\]
Taking the maximum over the blocks and passing to the limit
proves \eqref{eq:critical-state}. The same argument in the
impedance norms gives the limit for the square root of the
relative energy bound. Squaring gives \eqref{eq:critical-energy}.
\end{proof}

\section{Conclusions}\label{sec:conclusions}
In order to determine the coercivity properties of the Cosserat elastic energy on a half-strip the lateral boundary conditions play a pivotal role. In particular, the norm is defined by the the square root of twice the minimum elastic energy on the clamped trace space, whereas, for mixed lateral conditions, it defines a norm on the trace space modulo transverse translations. The limiting equilibrium is selected by the mean shear balance. More precisely, a finite-energy equilibrium belongs to \(H^1(\Omega)^3\) if and only if
\[
g_0+\frac{2\mu_c h_0}{b\beta}=0.
\]

For mixed lateral conditions, the optimal spatial decay rate is governed by the slower of the two attenuation mechanisms associated with the characteristic lengths \(\beta^{-1}\) and \(L/\pi\). Thus, the optimal decay exponent is given by
$
\alpha_{\mathrm{opt}}
=
\min\left\{\beta,\nu_1\right\},\,\nu_1=\frac{\pi}{L}.
$
When \(L\geq\pi/\beta\), the first transverse mode produces a linear polynomial correction in the uniform displacement and microrotation estimate and a quadratic correction in the relative energy estimate. For individual data, the coefficient in \eqref{eq:explicit-jordan-coefficient} characterizes the cancellation responsible for the absence of the linear correction. At the critical value \(\beta=\nu_1\), the mean component and the first transverse mode share the same exponential rate; nevertheless, only the first transverse mode contributes to the normalized operator limit. The Euclidean and impedance norms of the nilpotent part of this mode determine the corresponding leading constants and, consequently, the precise loss of uniformity as \(\beta\uparrow\nu_1\), as quantified in \cref{prop:critical-cost}.\\\color{black}
For clamped lateral conditions, we observe that a comprehensive analysis of the leading spectral values and corresponding generalized eigenspace is required to to identify the optimal spatial decay estimates as energy estimate alone is not sufficient to build the argument. The further difficulty posed by traction free lateral boundary condition  in order to develop the coercivity. To this end, we first need to identify the admissible rigid motion  analyzing the associated force and moment resultants.     Another natural direction concerns the singular limit
$
\mu_c\downarrow0$. In this regime, the mean relaxation length diverges, precluding an exponential decay estimate with a fixed positive rate that is uniform in \(\mu_c\), unless the slowly decaying mean component is suitably excluded.
\color{black}
\section*{Acknowledgements}
Hassam Khan thanks Professor Yibin Fu for his hospitality during
a visit to Keele University.

\section*{Declarations}
\noindent\textbf{Funding.} Hassam Khan received partial support from
the IMU--Simons Fellowship.

\par\noindent\textbf{Data and code availability.}
The analysis uses no empirical data. Figure~\ref{fig:rate} plots the
explicit decay exponent in \cref{subsec:tail-energy}. The Python
script \texttt{rate.py} is included in the source package.

\par\noindent\textbf{Declaration on the use of generative AI.}
OpenAI's ChatGPT was used in the preparation of this manuscript for several purposes: to independently check mathematical derivations and arguments, assist in developing and refining mathematical proofs, and improve the clarity and presentation of the mathematical exposition; to support the search and review of relevant literature; and to assist in preparing and checking the \LaTeX{} source code and plotting scripts. The authors have critically reviewed and edited all AI-assisted material and take full responsibility for the mathematical correctness, originality, and content of the manuscript.

\appendix
\section{Modal algebra and supplementary identities}
\label{app:modal-algebra}

The characteristic matrix in the proof of \cref{lem:stable-graph}
determines both the multiplicity of the spatial roots and the
coefficient of $s e^{-\nu_1s}$ in \eqref{eq:first-block-expansion}.

\subsection{Factorization of the characteristic determinant}
\label{app:factorization}

Fix $n\ge1$, write $\nu=\nu_n$ and set $t=\rho^2-\nu^2$.
With $p=(\nu,\rho)^\top$ and $p_{-}=(\nu,-\rho)^\top$, the matrix
of \eqref{eq:modal-ode} has the block representation
\[
 C_n(\rho)=
 \begin{pmatrix}
 M&-2\mu_c p\\
 -2\mu_c p_{-}^\top&\kappa t-4\mu_c
 \end{pmatrix},
 \qquad M=at I_2+(a-b)p\,p_{-}^\top .
\]
Here the transpose is algebraic for all $\rho\in\C$.
Since $p_{-}^\top p=-t$ and $\det(p\,p_{-}^\top)=0$,
\[
 \det M=a^2t^2+a(a-b)t\,p_{-}^\top p=abt^2,\qquad
 \operatorname{adj}(M)=bt I_2-(a-b)p\,p_{-}^\top .
\]
In particular $\operatorname{adj}(M)p=atp$. Expansion in the
last row and column, valid also at $t=0$, gives
\begin{align*}
 \det C_n(\rho)
 &= (\kappa t-4\mu_c)\det M
     -4\mu_c^2 p_{-}^\top\operatorname{adj}(M)p\\
 &= at^2(b\kappa t-4\mu_c b+4\mu_c^2)
  = ab\kappa t^2(t-\delta).
\end{align*}
At $\rho=\pm\nu$ the principal minor on indices $1,3$ is
\[
 -4\mu_c(a-b)\nu^2-4\mu_c^2\nu^2
 =-4\mu_c(\lambda_e+\mu_e)\nu^2<0.
\]
Thus the rank is two at each double root, including the case $a=b$.

\subsection{The coefficient of the first generalized eigenvector}
\label{app:jordan-coefficient}

To evaluate the limit in \eqref{eq:individual-jordan-limit},
take $n=1$ and write $\nu=\nu_1$. Define
\[
 v=\begin{pmatrix}1\\-1\\0\end{pmatrix},\qquad
 w=\frac{1}{a-\mu_e}
 \begin{pmatrix}(a+\mu_e)/\nu\\0\\-a\end{pmatrix},\qquad
 v_{\mathrm{s}}=\begin{pmatrix}\nu\\-s_1\\b\delta/(2\mu_c)\end{pmatrix}.
\]
The denominator $a-\mu_e=\lambda_e+\mu_e$ is positive.
At $\rho=-\nu$ the block representation gives $C_1(-\nu)v=0$ and
\[
 C_1(-\nu)w=
 \begin{pmatrix}(a+b)\nu\\-(a+b)\nu\\2\mu_c\end{pmatrix}
 =-C_1'(-\nu)v .
\]
At $\rho=-s_1$ the first two entries of $v_{\mathrm{s}}$ form the vector $p$
and $Mp=b\delta p$. The last component of $C_1(-s_1)v_{\mathrm{s}}$ is
\[
 2\mu_c\delta+(\kappa\delta-4\mu_c)
                 \frac{b\delta}{2\mu_c}=0 .
\]
Hence $e^{-\nu s}v$, $e^{-\nu s}(w+sv)$ and $e^{-s_1s}v_{\mathrm{s}}$
solve \eqref{eq:modal-ode}. By uniqueness of the bounded
extension, differentiation at $s=0$ gives
\[
 (\cA_1+\nu I_3)v=0,\qquad
 (\cA_1+\nu I_3)w=v,\qquad
 (\cA_1+s_1 I_3)v_{\mathrm{s}}=0 .
\]
Applying $\cA_1+\nu I_3$ to a linear relation between $v,w$
shows that they are independent. Since $s_1>\nu$, the vector
$v_{\mathrm{s}}$ belongs to a distinct generalized eigenspace.
The three vectors form a basis of $\C^3$.

The linear functional
\[
 \ell(z)=z_1+z_2+\frac{2\mu_c}{b(s_1+\nu)}z_3
\]
annihilates $v$ and $v_{\mathrm{s}}$ by $s_1^2-\nu^2=\delta$. Moreover,
\[
 \ell(w)=\frac{1}{a-\mu_e}
 \left(\frac{a+\mu_e}{\nu}
       -\frac{2a\mu_c}{b(s_1+\nu)}\right)
 >\frac{\mu_e}{\nu(a-\mu_e)}>0 ,
\]
since $\mu_c<b$ and $s_1+\nu>2\nu$.
The coefficient of $w$ in $F_1$ is therefore $\ell(F_1)/\ell(w)$.
As $\mathcal N_1$ sends $w$ to $v$ and annihilates $v,v_{\mathrm{s}}$,
\begin{equation}\label{eq:explicit-jordan-coefficient}
 \mathcal N_1 F_1=\frac{\ell(F_1)}{\ell(w)}v .
\end{equation}
For $\beta\ge\nu_1$, \eqref{eq:individual-jordan-limit}
and \eqref{eq:first-block-expansion} yield
\[
 \norm{S(s)F-PF}_{\cH}=O(e^{-\nu_1s})
 \quad\Longleftrightarrow\quad
 f_1+g_1+\frac{2\mu_c}{b(s_1+\nu_1)}h_1=0 .
\]

\makeatletter
\renewcommand{\@biblabel}[1]{#1.}
\makeatother
\providecommand{\bysame}{\leavevmode\hbox to3em{\hrulefill}\thinspace}
\providecommand{\MR}{\relax\ifhmode\unskip\space\fi MR }
\providecommand{\MRhref}[2]{%
  \href{http://www.ams.org/mathscinet-getitem?mr=#1}{#2}
}
\providecommand{\href}[2]{#2}

\end{document}